\documentclass{amsart}
\usepackage[utf8]{inputenc}
\usepackage{amsmath}
\usepackage{amssymb}
\usepackage{amsthm}
\usepackage{array}
\usepackage[style=numeric,isbn=false,natbib=true,giveninits,maxnames=1000]{biblatex}
\usepackage{commath}
\usepackage{enumitem}
\usepackage{float}
\usepackage{hyperref}
\usepackage{leftindex}
\usepackage{multirow}
\usepackage{mathtools}
\usepackage{subcaption}
\usepackage{thmtools}
\usepackage{tikz}
\usepackage[dvipsnames]{xcolor}

\usetikzlibrary{positioning, arrows.meta, intersections}

\calclayout

\makeatletter
\let\thmtools@orig@addtoreset\@addtoreset
\renewcommand*\@addtoreset[2]{%
  \thmtools@orig@addtoreset{#1}{#2}%
  \expandafter\xdef\csname theH#1\endcsname{%
    \expandafter\noexpand\csname theH#2\endcsname.%
    \noexpand\the\noexpand\value{#1}}%
}
\makeatother

\newcommand{\FF}{\mathbb{F}}
\newcommand{\ZZ}{\mathbb{Z}}
\newcommand{\rainbow}{rainbow}
\DeclareMathOperator{\UT}{UT}
\DeclareMathOperator{\Arc}{\mathsf{Arc}}
\DeclareMathOperator{\Cr}{\mathsf{Cr}}
\DeclareMathOperator{\Type}{\mathsf{type}}

\newcolumntype{C}{>{$}c<{$}}

\DeclareFieldFormat{url}{%
  \ifkeyword{extendedabstract}
    {Extended abstract}
    {\mkbibacro{URL}}%
  \addcolon\space\url{#1}}

\theoremstyle{plain}
\newtheorem{theorem}{Theorem}[section]
\newtheorem{proposition}[theorem]{Proposition}
\newtheorem{lemma}[theorem]{Lemma}
\newtheorem{corollary}[theorem]{Corollary}
\newtheorem{conjecture}[theorem]{Conjecture}

\theoremstyle{definition}
\newtheorem{definition}[theorem]{Definition}

\theoremstyle{remark}
\newtheorem{remark}[theorem]{Remark}

\title[Sum of arcs and chains]{Maximizing the sum of arcs and chains in $3$-noncrossing set partitions}
\author{Ming Yean Lim}
\date{\today}
\address{Department of Mathematics, University of Michigan, Ann Arbor, MI 48109, USA}
\email{mylim@umich.edu}
\thanks{The author is partially supported by NSF grant DMS-2401114.}

\begin{document}

\begin{abstract}
    We show that the sum of the number of arcs and maximal chains of odd length in a $3$-noncrossing set partition $\Lambda \vdash [n]$ is bounded above by $\nu(n) = \lfloor n(n+6) / 12 \rfloor$. Moreover, we show that the number of $3$-noncrossing set partitions which attain this bound is equal to $K_n = n / \gcd(n, 6)$ for $n \neq 7$.

    Combined with earlier work, these results imply an explicit lower bound of $K_n (q-1)^{\nu(n)}$ for the number of conjugacy classes in the unitriangular group over $\FF_q$, which we have conjectured to be asymptotically sharp.
\end{abstract}

\maketitle

\section{Introduction}\label{sec:intro}

Let $\UT_n(q)$ denote the group of $n \times n$ upper unitriangular matrices over $\FF_q$, and let $N_n(q)$ denote its number of irreducible complex representations, which is also the number of its conjugacy classes. The behavior of $N_n(q)$ remains a longstanding mystery. In a 1960 paper, Higman asked for the asymptotics and polynomiality of $N_n(q)$; see \cite[Theorem 3.2]{higman1960enumerating} and its following remarks. In a recent work \cite{lim2026asymptotics}, we proposed the following conjectural answer to the first of these questions:
\begin{conjecture}[\protect{\cite{lim2026asymptotics}}]\label{conj:main_conj}
    For $n \ge 1$, we have $N_n(q) \sim K_n q^{\nu(n)}$ as $q \to \infty$, where
    \begin{equation*}
        \nu(n) = \left\lfloor \frac{n(n+6)}{12} \right\rfloor,
    \end{equation*}
    and $K_n$ is the number of $3$-noncrossing set partitions $\Lambda \vdash [n]$ satisfying $\abs{\Arc(\Lambda)} + m_\mathrm{odd}(\Lambda) = \nu(n)$.
\end{conjecture}
The relevant definitions and notation will be given below. We have checked that our conjecture agrees with the data for $n \le 16$ from \cite{pak2015higman}. The exponent $\nu(n)$ appeared in earlier work of Vera-L\'opez and Arregi, who showed \cite[Theorem 12]{vera2003conjugacy} that
\begin{equation}\label{eqn:vera_lower_bound}
    N_n(q) \ge (q-1)^{\lfloor 2n/3 \rfloor} q^{\nu(n) - \lfloor 2n/3 \rfloor}.
\end{equation}

This conjecture originates from our study of the supercharacter theory \cite{andre1995basic, marberg2011combinatorial} for $\UT_n(q)$, where we observed that for small $n$, most irreducible characters of $\UT_n(q)$ are constituents of supercharacters whose shape is a $3$-noncrossing set partition. The decomposition of such supercharacters is made explicit in \cite{lim2026asymptotics}, whereas arbitrary supercharacters remain hard to decompose. Our results here give $\nu(n)$ a combinatorial interpretation. Combined with \cite{lim2026asymptotics}, we obtain the best known explicit lower bound
\begin{equation}\label{eqn:rough_lower_bound}
    N_n(q) \ge K_n (q-1)^{\nu(n)}
\end{equation}
for general $n$ and large $q$; see also \autoref{rmk:improved_bound}. Moreover, the above conjecture states that this is asymptotically sharp.

While our results here do not fully resolve \autoref{conj:main_conj}, they do show that the lower bound cannot be improved asymptotically by considering $3$-noncrossing set partitions. In analogy with the fact that nonabelian groups have fewer irreducible representations than abelian groups of the same cardinality, our hope is to show that supercharacters whose shapes are $3$-crossing have few irreducible constituents, hence do not contribute to the asymptotics of $N_n(q)$.

\subsection{Definitions}

We now explain the definitions and notation used in \autoref{conj:main_conj}.

Let $\Lambda$ be a set partition of $[n] = \{1, \ldots, n\}$; we denote this by $\Lambda \vdash [n]$. Let $\ell(\Lambda)$ denote the \emph{length} of $\Lambda$, which is simply its number of parts. Let $\Arc(\Lambda)$ denote the set of \emph{arcs} of $\Lambda$; these are pairs $(i, j)$ with $1 \le i < j \le n$ that are consecutive in some part of $\Lambda$. A \emph{crossing} of $\Lambda$ is a pair of arcs $((i, j), (k, l))$ with $i < k < j < l$. We say that arcs $\alpha, \beta$ of $\Lambda$ \emph{cross} if either $(\alpha, \beta)$ or $(\beta, \alpha)$ is a crossing. Let
\begin{equation*}
    \Cr(\Lambda) = \{(i, k) \mid ((i, j), (k, l)) \text{ is a crossing of } \Lambda \text{ for some } j, l\},
\end{equation*}
which is a set recording the starting points of the crossings of $\Lambda$.

Set partitions can be represented pictorially by drawing vertices $1, \ldots, n$ in order along a horizontal line, with arcs connecting vertex $i$ to vertex $j$ if $(i, j) \in \Arc(\Lambda)$, drawn above the line. This is called the \emph{standard representation}; see \cite{chen2007crossings, lim2026asymptotics} or \autoref{fig:rainbow_example} for examples.

Following \cite{chen2007crossings}, we say that $\Lambda$ is \emph{$3$-crossing} if there are $1 \le i < j < k < i' < j' < k' \le n$ such that $(i, i'), (j, j'), (k, k') \in \Arc(\Lambda)$; otherwise it is \emph{$3$-noncrossing}. For $k \ge 1$, a \emph{$k$-chain} in $\Lambda$ is a sequence $1 \le i_0 < i_1 < \cdots < i_{k+2} \le n$ such that $(i_j, i_{j+2}) \in \Arc(\Lambda)$ for all $0 \le j \le k$; see \cite{andre2004hecke, marberg2011combinatorial}. A \emph{maximal chain} in $\Lambda$ is a $k$-chain that cannot be extended to a $(k+1)$-chain (on either side). We call $k$ the \emph{length} of the maximal chain. Note that maximal chains partition the set of crossings of $\Lambda$, i.e.~every crossing is contained in a unique maximal chain.

Finally, we let $m(\Lambda)$ denote the number of maximal chains of $\Lambda$, and let $m_\mathrm{odd}(\Lambda)$ denote the number of maximal chains of $\Lambda$ of odd length.

\subsection{Main statements}

We can now state our results. We are primarily interested in the quantity $\abs{\Arc(\Lambda)} + m_\mathrm{odd}(\Lambda)$ of \autoref{conj:main_conj}, over the collection of $3$-noncrossing set partitions $\Lambda \vdash [n]$. The first result states that it is bounded above by $\nu(n)$:

\begin{theorem}\label{thm:max_arc_plus_m}
    Let $n \ge 1$. For any $3$-noncrossing set partition $\Lambda \vdash [n]$, we have
    \begin{equation*}
        \abs{\Arc(\Lambda)} + m_\mathrm{odd}(\Lambda) \le \abs{\Arc(\Lambda)} + m(\Lambda) \le \nu(n).
    \end{equation*}
\end{theorem}

We call a set partition $\Lambda \vdash [n]$ \emph{extremal} if it is $3$-noncrossing and attains the above upper bounds, i.e.~$\abs{\Arc(\Lambda)} + m_\mathrm{odd}(\Lambda) = \nu(n)$. Thus $K_n$ is the number of extremal set partitions $\Lambda \vdash [n]$. The second result gives it a closed form:

\begin{theorem}\label{thm:K_closed_form}
    For $n \ge 1$, we have
    \begin{equation*}
        K_n = \begin{cases}
            n/\gcd(n, 6) & \text{if } n \neq 7, \\
            8 & \text{if } n = 7.
        \end{cases}
    \end{equation*}
\end{theorem}

In particular, $K_n \ge 1$, so equality in \autoref{thm:max_arc_plus_m} is attained. The extremal set partitions are explicitly constructed in the proof.

\subsection{Outline}

This paper is structured as follows:
\begin{enumerate}[label=\textbf{\textsection \arabic*}]
    \setcounter{enumi}{1}
    \item proves some preliminary results on chains in set partitions.
    \item proves \autoref{thm:max_arc_plus_m}, essentially by expressing the difference $\nu(n) - \left(\abs{\Arc(\Lambda)} + m(\Lambda)\right)$ as a sum of nonnegative terms (\autoref{lem:identity}).
    \item uses the aforementioned expression to give a first characterization of extremal set partitions (\autoref{prop:extremal_characterization}).
    \item proves that certain configurations of arcs cannot occur in extremal set partitions (\autoref{prop:extremal_forbidden}).
    \item shows that the configuration of arcs is rather rigid (\autoref{prop:covering_arcs_adjacent})---$\Arc(\Lambda)$ is a union of \emph{rainbows} (\autoref{def:rainbow}).
    \item shows that there are at least $3$ rainbows in extremal set partitions (\autoref{lem:3_rainbows}). We also study how the rainbows mesh together (\autoref{lem:extremal_determined_by_outer_arcs}).
    \item shows that there are at most $4$ rainbows (\autoref{lem:at_most_4_rainbows}). Using this, we explicitly parameterize extremal set partitions (roughly) by the sizes of their rainbows (\autoref{lem:param_v2}), proving \autoref{thm:K_closed_form}.
    \item counts the number of extremal set partitions of a given length.
\end{enumerate}

\section{Two parts}\label{sec:two_parts}

Recall that a \emph{weak composition} of $n$ is a tuple of nonnegative integers $\rho = (\rho_1, \ldots, \rho_k)$ such that $\sum_{i=1}^k \rho_i = n$; we denote this by $\rho \vDash n$. We call $k$ the \emph{length} of the weak composition $\rho$. Moreover, $\rho$ is called a \emph{composition} if its entries are all positive.

\begin{definition}
    Let $\Lambda \vdash [n]$ be a set partition with at most two parts. Let $X \in \Lambda$ be the part containing $1$. Then there is a unique composition $\rho = (\rho_1, \ldots, \rho_k) \vDash n$ such that
    \begin{equation*}
        X = \bigcup_{\substack{1 \le i \le k \\ i \text{ odd}}} \{\rho_1 + \cdots + \rho_{i-1} + 1, \ldots, \rho_1 + \cdots + \rho_i\}.
    \end{equation*}
    We call $\rho$ the \emph{type} of $\Lambda$, and write $\Type(\Lambda) = \rho$.
\end{definition}

In the above definition, note that if $\Lambda = \{X, Y\}$ has two parts, then
\begin{equation*}
    Y = \bigcup_{\substack{1 \le i \le k \\ i \text{ even}}} \{\rho_1 + \cdots + \rho_{i-1} + 1, \ldots, \rho_1 + \cdots + \rho_i\}.
\end{equation*}
For $1 \le i \le k$, we call the set $\{\rho_1 + \cdots + \rho_{i-1} + 1, \ldots, \rho_1 + \cdots + \rho_i\}$ the \emph{$i$\textsuperscript{th} consecutive block} of $\Lambda = \{X, Y\}$, so that $X$ and $Y$ are each unions of consecutive blocks.

Let $\Lambda \vdash [n]$ be an arbitrary set partition. Let $X, Y \in \Lambda$ be distinct parts. There is a unique order-preserving bijection $\iota \colon X \cup Y \to [c]$, where $c = \abs{X} + \abs{Y}$. We set $\Type(X, Y) = \Type(\{\iota(X), \iota(Y)\})$. We extend the definition of consecutive blocks to the pair $\{X, Y\}$ in the obvious way, so that $\Type(X, Y)$ simply records the sizes of the consecutive blocks.


Note that each maximal chain of $\Lambda \vdash [n]$ involves exactly two parts of $\Lambda$, namely the parts containing $i_0$ and $i_1$ in the notation of the introduction. For distinct parts $X, Y \in \Lambda$, let $m(X, Y)$ denote the number of maximal chains in $\Lambda$ involving $X$ and $Y$. Thus,
\begin{equation*}
    m(\Lambda) = \sum_{\{X, Y\} \in \binom{\Lambda}{2}} m(X, Y).
\end{equation*}

\begin{lemma}\label{lem:m_eq}
    Let $\Lambda \vdash [n]$ and let $X, Y \in \Lambda$ be distinct parts. Let $\Type(X, Y) = (\rho_1, \ldots, \rho_k)$. Then
    \begin{equation*}
        m(X, Y) = \begin{cases}
            1 + \# \{3 \le i \le k-2 \mid \rho_i \ge 2\} & \text{if } k \ge 4, \\
            0 & \text{otherwise}.
        \end{cases}
    \end{equation*}
\end{lemma}
\begin{proof}
    Without loss of generality we assume that $\Lambda = \{X, Y\}$. Let $G = (V, E)$ be the graph having vertices $V = \Cr(\Lambda)$ and edge set
    \begin{equation*}
        E = \{\{(i_0, i_1), (i_1, i_2)\} \mid 1 \le i_0 < i_1 < i_2 < i_3 < i_4 \le n \text { is a 2-chain for some } i_3, i_4 \}.
    \end{equation*}
    Thus, $m(X, Y)$ is the number of connected components of $G$. Note that $G$ is a forest, so $m(X, Y) = \abs{V} - \abs{E}$. If $k \le 3$, then $V = \emptyset$, so $m(X, Y) = 0$. Otherwise if $k \ge 4$, then $\abs{V} = k-3$, and $\abs{E} = \#\{3 \le i \le k-2 \mid \rho_i = 1\}$. For the latter equality, let $1 \le i_0 < i_1 < i_2 < i_3 < i_4 \le n$ be a $2$-chain, and suppose that $i_2$ lies in the $i$\textsuperscript{th} consecutive block of $\{X, Y\}$. Then $\rho_i = 1$ and $3 \le i \le k-2$. Conversely, if $\rho_i = 1$ and $3 \le i \le k-2$, then the $i$\textsuperscript{th} consecutive block of $\{X, Y\}$ is a singleton, say $\{i_2\}$, and $i_2$ is part of a $2$-chain. Thus,
    \begin{align*}
        m(X, Y)
        &= \abs{V} - \abs{E}
        = k-3 - \#\{3 \le i \le k-2 \mid \rho_i = 1\} \\
        &= 1 + k-4 - \#\{3 \le i \le k-2 \mid \rho_i = 1\}
        = 1 + \#\{3 \le i \le k-2 \mid \rho_i \ge 2\},
    \end{align*}
    as required.
\end{proof}

For distinct parts $X, Y \in \Lambda$, let $s(X, Y) = \frac{1}{2}(\abs{X} + \abs{Y}) - m(X, Y) - 1$ denote the \emph{slack} of the pair $\{X, Y\}$.

\begin{lemma}\label{lem:slack_nonneg}
    Let $\Lambda \vdash [n]$. For distinct parts $X, Y \in \Lambda$, the slack $s(X, Y) \in \frac{1}{2} \ZZ$ is nonnegative.
\end{lemma}
\begin{proof}
    We need to show that $\abs{X} + \abs{Y} \ge 2 + 2m(X, Y)$. Let $\Type(X, Y) = (\rho_1, \ldots, \rho_k)$. If $k \le 3$, then $\abs{X} + \abs{Y} \ge 2 = 2 + 2m(X, Y)$. Otherwise if $k \ge 4$, then
    \begin{equation}\label{eqn:slack_nonneg}
        \abs{X} + \abs{Y}
        = \sum_{i=1}^k \rho_i
        \ge 4 + \sum_{i=3}^{k-2} \rho_i
        \ge 4 + 2 \cdot \# \{3 \le i \le k-2 \mid \rho_i \ge 2\} = 2 + 2 m(X, Y)
    \end{equation}
    as required.
\end{proof}

From the proof of the above lemma, we get:
\begin{lemma}\label{lem:slack_eq_zero_iff}
    Let $\Lambda \vdash [n]$. For distinct parts $X, Y \in \Lambda$, $s(X, Y) = 0$ if and only if either $\abs{X} = \abs{Y} = 1$ or $\Type(X, Y) = (1, 1, \underbrace{2, 2, \ldots, 2}_{\mathclap{\text{\tiny zero or more 2s}}}, 1, 1)$.
\end{lemma}

\section{The upper bound}\label{sec:upper_bound}

In this section, we prove \autoref{thm:max_arc_plus_m}. For a set partition $\Lambda \vdash [n]$, let $V(\Lambda)$ denote the set of parts of $\Lambda$ of even cardinality. Let $E(\Lambda)$ denote the set of $\{X, Y\} \in \binom{\Lambda}{2}$ with $\abs{X}, \abs{Y} \ge 2$ and $s(X, Y) = 0$.

\begin{lemma}\label{lem:endpoints_even}
    If $\{X, Y\} \in E(\Lambda)$, then $\abs{X}$ and $\abs{Y}$ are even.
\end{lemma}
\begin{proof}
    This follows from \autoref{lem:slack_eq_zero_iff}. Indeed, we have $\Type(X, Y) = (1, 1, 2, 2, \ldots, 2, 1, 1)$, and $X$ accounts for exactly one of the $1$s at the start, and exactly one of the $1$s at the end.
\end{proof}

By the above lemma, $G(\Lambda) = (V(\Lambda), E(\Lambda))$ is a well-defined graph.

\begin{lemma}\label{lem:triangle_free}
    If $\Lambda \vdash [n]$ is a $3$-noncrossing set partition, then $G(\Lambda)$ is triangle-free.
\end{lemma}
\begin{proof}
    Suppose $X, Y, Z \in V(\Lambda)$ are distinct vertices such that $s(X, Y) = s(Y, Z) = s(X, Z) = 0$. Let $x_1 < x_2$ denote the smallest two elements of $X$, and similarly let $y_1 < y_2$ and $z_1 < z_2$ denote the smallest two elements of $Y$ and $Z$ respectively. Without loss of generality, we assume that $x_1 < y_1 < z_1$. Since $s(X, Z) = 0$, by \autoref{lem:slack_eq_zero_iff}, $z_1 < x_2$. Similarly, $s(X, Y) = 0$ implies $x_2 < y_2$, and $s(Y, Z) = 0$ implies $y_2 < z_2$. Thus $x_1 < y_1 < z_1 < x_2 < y_2 < z_2$ gives a $3$-crossing, contradiction.
\end{proof}

Let $\ell_\mathrm{even}(\Lambda)$ and $\ell_\mathrm{odd}(\Lambda)$ denote the number of parts of $\Lambda$ of even and odd cardinality respectively, so that $\abs{V(\Lambda)} = \ell_\mathrm{even}(\Lambda)$ and $\ell_\mathrm{even}(\Lambda) + \ell_\mathrm{odd}(\Lambda) = \ell(\Lambda)$.

\begin{lemma}\label{lem:identity}
    Let $\Lambda \vdash [n]$ be a set partition without singletons. Then
    \begin{align*}
        & n(n+6) - 12\left(\abs{\Arc(\Lambda)} + m(\Lambda)\right) \\
        &= (n - 3 \ell(\Lambda))^2 + 3 \ell_\mathrm{odd}(\Lambda)^2 + 3 \left( \ell_\mathrm{even}(\Lambda)^2 - 4 \abs{E(\Lambda)} \right) + 12 \sum_{\{X, Y\} \in \binom{\Lambda}{2}} \sigma(X, Y),
    \end{align*}
    where $\sigma(X, Y) = \max(0, \lceil s(X, Y) \rceil - 1)$.
\end{lemma}
\begin{proof}
    We compute
    \begin{align*}
        \sum_{\{X, Y\} \in \binom{\Lambda}{2}} \sigma(X, Y)
        &= \sum_{\{X, Y\} \in \binom{\Lambda}{2}} \max(0, \lceil s(X, Y) \rceil - 1) \\
        &= \sum_{\{X, Y\} \in \binom{\Lambda}{2}} \left(\lceil s(X, Y) \rceil - 1\right) + \sum_{\substack{\{X, Y\} \in \binom{\Lambda}{2} \\ s(X, Y) = 0}} 1 \\
        &= \sum_{\{X, Y\} \in \binom{\Lambda}{2}} \left(s(X, Y) - 1\right) + \frac{1}{2} \#\left\{\{X, Y\} \in {\textstyle \binom{\Lambda}{2}} \mid \abs{X} + \abs{Y} \text{ is odd} \right\} + \abs{E(\Lambda)} \\
        &= \left(\sum_{\{X, Y\} \in \binom{\Lambda}{2}} s(X, Y)\right) - \binom{\ell(\Lambda)}{2} + \frac{1}{2} \ell_\mathrm{odd}(\Lambda) \ell_\mathrm{even}(\Lambda) + \abs{E(\Lambda)}.
    \end{align*}
    We used the assumption that $\Lambda$ does not have singletons in the third equality. From
    \begin{align*}
        \sum_{\{X, Y\} \in \binom{\Lambda}{2}} s(X, Y)
        &= \sum_{\{X, Y\} \in \binom{\Lambda}{2}} \left(\frac{1}{2}\left(\abs{X} + \abs{Y}\right) - m(X, Y) - 1\right) \\
        &= \frac{1}{2}(\ell(\Lambda)-1)n - m(\Lambda) - \binom{\ell(\Lambda)}{2}, \\
        \ell_\mathrm{odd}(\Lambda) \ell_\mathrm{even}(\Lambda)
        &= \frac{1}{2}\left(\ell(\Lambda)^2 - \ell_\mathrm{odd}(\Lambda)^2 - \ell_\mathrm{even}(\Lambda)^2\right),
    \end{align*}
    and $\abs{\Arc(\Lambda)} = n - \ell(\Lambda)$, we get
    \begin{multline*}
        \sum_{\{X, Y\} \in \binom{\Lambda}{2}} \sigma(X, Y)
        = \frac{1}{2}(\ell(\Lambda)-1)n - 2\binom{\ell(\Lambda)}{2} + \frac{1}{4} \ell(\Lambda)^2 + (n - \ell(\Lambda)) \\ - \frac{1}{4} \ell_\mathrm{odd}(\Lambda)^2 - \frac{1}{4} \ell_\mathrm{even}(\Lambda)^2 + \abs{E(\Lambda)} - \abs{\Arc(\Lambda)} - m(\Lambda).
    \end{multline*}
    We can easily check that
    \begin{equation*}
        \frac{1}{2}(\ell(\Lambda)-1)n - 2\binom{\ell(\Lambda)}{2} + \frac{1}{4} \ell(\Lambda)^2 + (n - \ell(\Lambda)) = \frac{1}{12} n(n+6) - \frac{1}{12} (n - 3\ell(\Lambda))^2.
    \end{equation*}
    Substituting this into the previous equation and rearranging gives the result.
\end{proof}

\begin{proof}[Proof of \autoref{thm:max_arc_plus_m}]
    Note that removing singletons from $\Lambda$ preserves $\abs{\Arc(\Lambda)}$, $m(\Lambda)$, and $3$-noncrossingness. Since $\nu(n)$ is (weakly) increasing, we may assume that $\Lambda$ does not contain singletons. By Mantel's theorem \cite[Theorem 1.1.1]{zhao2023graph} (see \cite{mantel1907problem} for the original) and \autoref{lem:triangle_free}, $\abs{E(\Lambda)} \le \ell_\mathrm{even}(\Lambda)^2 / 4$. Thus, all terms on the right-hand side of the equation in \autoref{lem:identity} are nonnegative. The conclusion follows.
\end{proof}

\section{A characterization of extremal set partitions}\label{sec:extremal_characterization}

Let $n \ge 1$. Recall the definition of extremal set partitions from the introduction. We have the following properties of extremal set partitions:
\begin{proposition}\label{prop:extremal_properties}
    Suppose $n \ge 2$. If $\Lambda \vdash [n]$ is extremal, then
    \begin{enumerate}[label=(\roman*)]
        \item $\Lambda$ does not contain singletons;
        \item for distinct parts $X, Y \in \Lambda$, $s(X, Y) \le 1$;
        \item if $n$ is odd, then $\ell_\mathrm{odd}(\Lambda) = 1$; otherwise $\ell_\mathrm{odd}(\Lambda) = 0$;
        \item $\abs{n - 3\ell(\Lambda)} \le 2$, so $\ell(\Lambda) \in \{\lfloor n/3 \rfloor, \lceil n/3 \rceil\}$;
        \item $G(\Lambda)$ is a complete bipartite graph with parts of sizes $\lfloor \ell_\mathrm{even}(\Lambda)/2 \rfloor$ and $\lceil \ell_\mathrm{even}(\Lambda)/2 \rceil$;
        \item all maximal chains of $\Lambda$ have length $1$.
    \end{enumerate}
\end{proposition}

In fact, extremal set partitions are characterized by these properties.

\begin{proposition}\label{prop:extremal_characterization}
    Suppose $n \ge 2$. Let $\Lambda \vdash [n]$ be a $3$-noncrossing set partition satisfying properties (ii)--(vi) of \autoref{prop:extremal_properties}. Then $\Lambda$ is extremal.
\end{proposition}

To prove the above propositions, we need a few lemmas.
\begin{lemma}\label{lem:d_periodic}
    The function $d(n) = n(n+6) - 12 \nu(n)$ has period $6$.
\end{lemma}
\begin{proof}
    We compute that
    \begin{align*}
        d(n+6)
        &= (n+6)(n+12) - 12 \left\lfloor \frac{(n+6)(n+12)}{12} \right\rfloor \\
        &= n(n+6) + 12(n+6) - 12 \left\lfloor \frac{n(n+6)}{12} + n + 6 \right\rfloor \\
        &= n(n+6) - 12 \nu(n)
        = d(n). \qedhere
    \end{align*}
\end{proof}

\begin{lemma}\label{lem:d_le}
    For $n \in \ZZ$, we have $0 \le d(n) \le 7$.
\end{lemma}
\begin{proof}
    We have the following table of values of $d(n)$:
    \begin{center}
    \begin{tabular}{|C|C|C|C|C|C|C|}
        \hline
        n & 0 & 1 & 2 & 3 & 4 & 5 \\
        \hline
        d(n) & 0 & 7 & 4 & 3 & 4 & 7 \\
        \hline
    \end{tabular}
    \end{center}
    We conclude by the previous lemma.
\end{proof}

\begin{proof}[Proof of \autoref{prop:extremal_properties}]
    First note that by \autoref{thm:max_arc_plus_m}, we have $m_\mathrm{odd}(\Lambda) = m(\Lambda)$.
    \begin{enumerate}[label=(\roman*)]
        \item If $\Lambda$ has singletons, then by \autoref{thm:max_arc_plus_m} and the observation in its proof, $\abs{\Arc(\Lambda)} + m_\mathrm{odd}(\Lambda) \le \nu(n-1)$, which is strictly less than $\nu(n)$ if $n \ge 2$.

        \item Let $X, Y \in \Lambda$ be distinct parts. By \autoref{lem:identity} and \autoref{lem:d_le}, we see that $\sigma(X, Y) = 0$, hence $s(X, Y) \le 1$.

        \item By \autoref{lem:identity} and \autoref{lem:d_le}, we have $3 \ell_\mathrm{odd}(\Lambda)^2 \le 7$, so $\ell_\mathrm{odd}(\Lambda) \le 1$. The claim follows from $n = \sum_{X \in \Lambda} \abs{X} \equiv \ell_\mathrm{odd}(\Lambda) \pmod{2}$.

        \item By \autoref{lem:identity} and \autoref{lem:d_le}, we have $(n - 3 \ell(\Lambda))^2 \le 7$, so $\abs{n - 3\ell(\Lambda)} \le 2$. Thus, $\abs{\ell(\Lambda) - n/3} < 1$.

        \item By \autoref{lem:identity} and \autoref{lem:d_le}, we have $3 \left( \ell_\mathrm{even}(\Lambda)^2 - 4 \abs{E(\Lambda)} \right) \le 7$, so
            \begin{equation*}
                0 \le \ell_\mathrm{even}(\Lambda)^2 - 4 \abs{E(\Lambda)} \le 2.
            \end{equation*}
            It follows that $\abs{E(\Lambda)} = \lfloor \ell_\mathrm{even}(\Lambda)^2 / 4 \rfloor$, so we are in the equality case of Mantel's theorem. The claim follows from \cite[Remark 1.1.2]{zhao2023graph}.

        \item Suppose we have a maximal chain of length greater than $1$. Then its length is at least $3$. Say that the maximal chain starts as $i_0 < i_1 < i_2 < i_3 < i_4 < i_5$. Let $X \in \Lambda$ be such that $i_0, i_2, i_4 \in X$, and let $Y \in \Lambda$ be such that $i_1, i_3, i_5 \in Y$.

            Write $\Type(X, Y) = (\rho_1, \ldots, \rho_k)$. Then $k \ge 6$, and there are two consecutive $1$s among $\rho_3, \ldots, \rho_{k-2}$. Hence,
            \begin{equation*}
                \abs{X} + \abs{Y}
                = \sum_{i=1}^k \rho_i
                \ge 4 + \sum_{i=3}^{k-2} \rho_i
                \ge 4 + 2 + 2 \cdot \# \{3 \le i \le k-2 \mid \rho_i \ge 2\} = 4 + 2 m(X, Y),
            \end{equation*}
            cf.~\eqref{eqn:slack_nonneg}. By (ii), the above inequalities are in fact equalities. In particular, $\rho_1 = \rho_2 = \rho_{k-1} = \rho_{k} = 1$, and there are precisely two $1$s among $\rho_3, \ldots, \rho_{k-2}$, which are consecutive, with the others equal to $2$. Together with the previous observations, we have $\Type(X, Y) = (1,1,\underbrace{2,\ldots,2}_{\mathclap{\text{\tiny zero or more 2s}}},1,1,\underbrace{2,\ldots,2}_{\mathclap{\text{\tiny zero or more 2s}}},1,1)$, so $\abs{X}, \abs{Y}$ are odd, contradicting (iii). \qedhere
    \end{enumerate}
\end{proof}

\begin{proof}[Proof of \autoref{prop:extremal_characterization}]
    We first show that $\Lambda$ does not contain singletons. Suppose $X \in \Lambda$ is a singleton. Let $Y \in \Lambda$ be any other part. By (iii), $\abs{Y}$ is even. By (ii), $s(X, Y) = \frac{1}{2}$. By \autoref{lem:m_eq}, $m(X, Y) = 0$. Then $\abs{Y} = 2s(X, Y) + 2m(X, Y) + 2 - \abs{X} = 2$. It follows that $n = 2 \ell(\Lambda) - 1$. Then $\ell(\Lambda) + 1 = \abs{n - 3 \ell(\Lambda)} \le 2$ by (iv), so $\ell(\Lambda) = 1$. This contradicts $n \ge 2$.

    Now by (iv), $(n - 3\ell(\Lambda))^2 \le 4$. By (iii), $\ell_\mathrm{odd}(\Lambda)^2 \le 1$. By (v), $\abs{E(\Lambda)} = \lfloor \ell_\mathrm{even}(\Lambda)^2 / 4 \rfloor$, so $\ell_\mathrm{even}(\Lambda)^2 - 4 \abs{E(\Lambda)} \le 1$. By (ii), $\sigma(X, Y) = 0$ for distinct parts $X, Y \in \Lambda$. By \autoref{lem:identity}, $n(n+6) - 12\left(\abs{\Arc(\Lambda)} + m(\Lambda)\right) \le 10$. Since $\Lambda$ is $3$-noncrossing, by \autoref{thm:max_arc_plus_m} and (vi), we conclude that $\abs{\Arc(\Lambda)} + m_\mathrm{odd}(\Lambda) = \abs{\Arc(\Lambda)} + m(\Lambda) = \nu(n)$.
\end{proof}

\section{Forbidden configurations}\label{sec:forbidden}

In this section, we show that extremality of a set partition forbids certain configurations of arcs:

\begin{proposition}\label{prop:extremal_forbidden}
    Suppose $n \ge 8$. Let $\Lambda \vdash [n]$ be extremal and let $(a, b) \in \Arc(\Lambda)$. If $(i, j), (k, l) \in \Arc(\Lambda)$, then none of the following can hold:
    \begin{enumerate}[label=(\roman*)]
        \item $a < i < j = k < l < b$;
        \item $a < i < j < k < l < b$;
        \item $a < i < k < j < l < b$;
        \item $i < k < a < b < j < l$.
    \end{enumerate}
\end{proposition}

\tikzset{
    lbl/.style={below=3pt, text height=1.5ex, text depth=0.25ex}
}
\begin{figure}[H]
    \vspace{-20pt}
    \centering
    \begin{subfigure}[t]{0.48\linewidth}
        \centering
        \begin{tikzpicture}
            \draw[thick] (1,0) to[out=60, in=120] (5,0);
            \draw[thick] (2,0) to[out=60, in=120] (3,0);
            \draw[thick] (3,0) to[out=60, in=120] (4,0);
            \draw (1,0) circle (1.5pt) [fill=black] node[lbl] {$a$};
            \draw (2,0) circle (1.5pt) [fill=black] node[lbl] {$i$};
            \draw (3,0) circle (1.5pt) [fill=black] node[lbl] {$j{=}k$};
            \draw (4,0) circle (1.5pt) [fill=black] node[lbl] {$l$};
            \draw (5,0) circle (1.5pt) [fill=black] node[lbl] {$b$};
        \end{tikzpicture}
        \caption*{(i) $a < i < j = k < l < b$}
    \end{subfigure}%
    \begin{subfigure}[t]{0.48\linewidth}
        \centering
        \begin{tikzpicture}
            \draw[thick] (1,0) to[out=60, in=120] (6,0);
            \draw[thick] (2,0) to[out=60, in=120] (3,0);
            \draw[thick] (4,0) to[out=60, in=120] (5,0);
            \draw (1,0) circle (1.5pt) [fill=black] node[lbl] {$a$};
            \draw (2,0) circle (1.5pt) [fill=black] node[lbl] {$i$};
            \draw (3,0) circle (1.5pt) [fill=black] node[lbl] {$j$};
            \draw (4,0) circle (1.5pt) [fill=black] node[lbl] {$k$};
            \draw (5,0) circle (1.5pt) [fill=black] node[lbl] {$l$};
            \draw (6,0) circle (1.5pt) [fill=black] node[lbl] {$b$};
        \end{tikzpicture}
        \caption*{(ii) $a < i < j < k < l < b$}
    \end{subfigure}
    \begin{subfigure}[t]{0.48\linewidth}
        \centering
        \begin{tikzpicture}
            \draw[thick] (1,0) to[out=60, in=120] (6,0);
            \draw[thick] (2,0) to[out=60, in=120] (4,0);
            \draw[thick] (3,0) to[out=60, in=120] (5,0);
            \draw (1,0) circle (1.5pt) [fill=black] node[lbl] {$a$};
            \draw (2,0) circle (1.5pt) [fill=black] node[lbl] {$i$};
            \draw (3,0) circle (1.5pt) [fill=black] node[lbl] {$k$};
            \draw (4,0) circle (1.5pt) [fill=black] node[lbl] {$j$};
            \draw (5,0) circle (1.5pt) [fill=black] node[lbl] {$l$};
            \draw (6,0) circle (1.5pt) [fill=black] node[lbl] {$b$};
        \end{tikzpicture}
        \caption*{(iii) $a < i < k < j < l < b$}
    \end{subfigure}%
    \begin{subfigure}[t]{0.48\linewidth}
        \centering
        \begin{tikzpicture}
            \draw[thick] (1,0) to[out=60, in=120] (5,0);
            \draw[thick] (2,0) to[out=60, in=120] (6,0);
            \draw[thick] (3,0) to[out=60, in=120] (4,0);
            \draw (1,0) circle (1.5pt) [fill=black] node[lbl] {$i$};
            \draw (2,0) circle (1.5pt) [fill=black] node[lbl] {$k$};
            \draw (3,0) circle (1.5pt) [fill=black] node[lbl] {$a$};
            \draw (4,0) circle (1.5pt) [fill=black] node[lbl] {$b$};
            \draw (5,0) circle (1.5pt) [fill=black] node[lbl] {$j$};
            \draw (6,0) circle (1.5pt) [fill=black] node[lbl] {$l$};
        \end{tikzpicture}
        \caption*{(iv) $i < k < a < b < j < l$}
    \end{subfigure}
    \caption{Configurations forbidden by \autoref{prop:extremal_forbidden}.}
\end{figure}

It follows from (i)--(iii) that two arcs under a shared arc have to be nested. More precisely,

\begin{corollary}\label{cor:extremal_arcs_nested}
    Suppose $n \ge 8$. Let $\Lambda \vdash [n]$ be extremal. Fix an arc $(a, b) \in \Arc(\Lambda)$. Let $(i, j), (k, l) \in \Arc(\Lambda)$ be such that $a < i,j,k,l < b$. If $i < k$, then $a < i < k < l < j < b$.
\end{corollary}

Now we prove \autoref{prop:extremal_forbidden}. We start with a few lemmas.

\begin{lemma}\label{lem:bipartite_parts_nonempty}
    Suppose $n \ge 8$. Then for any extremal $\Lambda \vdash [n]$, $\ell_\mathrm{even}(\Lambda) \ge 2$. In particular, the complete bipartite graph $G(\Lambda)$ has two nonempty parts.
\end{lemma}
\begin{proof}
    If $n = 8$, then \autoref{prop:extremal_properties} implies that $\ell_\mathrm{even}(\Lambda) = \ell(\Lambda) \ge \lfloor 8/3 \rfloor = 2$. If $n \ge 9$, then \autoref{prop:extremal_properties} implies that $\ell_\mathrm{even}(\Lambda) \ge \ell(\Lambda) - 1 \ge \lfloor n/3 \rfloor - 1 \ge 3 - 1 = 2$.
\end{proof}

\begin{lemma}\label{lem:m_eq_0_implies_card_eq_2}
    Let $\Lambda \vdash [n]$ be extremal. Let $X, Y \in \Lambda$ be distinct parts. If $m(X, Y) = 0$, then $\abs{X} = \abs{Y} = 2$ and $s(X, Y) = 1$.
\end{lemma}
\begin{proof}
    We have $\abs{X} + \abs{Y} = 2 s(X, Y) + 2 m(X, Y) + 2 \le 4$ by \autoref{prop:extremal_properties} (ii). Together with \autoref{prop:extremal_properties} (i), we obtain $\abs{X} = \abs{Y} = 2$.
\end{proof}

\begin{lemma}\label{lem:type_le_2}
    Let $\Lambda \vdash [n]$ be extremal such that $\ell_\mathrm{even}(\Lambda) \ge 2$. Let $X, Y \in \Lambda$ be distinct parts. Write $\Type(X, Y) = (\rho_1, \ldots, \rho_k)$. Then
    \begin{enumerate}[label=(\roman*)]
        \item for $1 \le i \le k$, we have $\rho_i \le 2$;
        \item for $3 \le i \le k-2$, we have $\rho_i = 2$;
        \item if $k \ge 4$, then $\rho_1 + \rho_2 \le 3$ and $\rho_{k-1} + \rho_k \le 3$.
    \end{enumerate}
\end{lemma}
\begin{proof}
    By \autoref{lem:slack_nonneg} and \autoref{prop:extremal_properties} (ii), $s(X, Y) \in \{0, 1/2, 1\}$. If $k \le 3$, then by \autoref{lem:m_eq}, $m(X, Y) = 0$. The result follows easily from \autoref{lem:m_eq_0_implies_card_eq_2}. For the remainder of the proof, we assume that $k \ge 4$. If $s(X, Y) = 0$, then we apply \autoref{lem:slack_eq_zero_iff}.

    If $s(X, Y) = 1$, then $X, Y \in V(\Lambda)$ are in the same part of the complete bipartite graph $G(\Lambda)$. By \autoref{prop:extremal_properties} (v), the other part of $G(\Lambda)$ is nonempty. Let $Z$ be in the other part, so that $s(X, Z) = s(Y, Z) = 0$. Let $\alpha_X, \beta_X \in \Arc(\Lambda)$ denote the first and last arcs of $X$ respectively, and similarly for $Y$ and $Z$. Then by \autoref{lem:slack_eq_zero_iff}, $\alpha_Z$ crosses both $\alpha_X$ and $\alpha_Y$. Since $\Lambda$ is $3$-noncrossing, $\alpha_X$ does not cross $\alpha_Y$, so $(\rho_1, \rho_2) \neq (1, 1)$, hence $\rho_1 + \rho_2 \ge 3$. Similarly by considering last arcs, we get $\rho_{k-1} + \rho_k \ge 3$. From \eqref{eqn:slack_nonneg},
    \begin{equation*}
        4 + 2m(X, Y)
        = \abs{X} + \abs{Y}
        = \sum_{i=1}^k \rho_i
        \ge 6 + \sum_{i=3}^{k-2} \rho_i
        \ge 6 + 2 \cdot \# \{3 \le i \le k-2 \mid \rho_i \ge 2\} = 4 + 2 m(X, Y),
    \end{equation*}
    so all inequalities are equalities. Thus, $\rho_1 + \rho_2 = \rho_{k-1} + \rho_k = 3$, and for $3 \le i \le k-2$, $\rho_i = 2$.

    Finally suppose that $s(X, Y) = 1/2$. Without loss of generality, assume that $\abs{X}$ is odd and $\abs{Y}$ is even. From $s(X, Y) = 1/2$, we get $\abs{X} + \abs{Y} = 3 + 2 m(X, Y)$. From \eqref{eqn:slack_nonneg}, we see that $\rho_1 + \rho_2 + \rho_{k-1} + \rho_k \le 5$. Thus $\rho_1, \rho_2, \rho_{k-1}, \rho_k \le 2$, and either $(\rho_1, \rho_2) = (1, 1)$ or $(\rho_{k-1}, \rho_k) = (1, 1)$. We deduce that either $\alpha_X$ and $\alpha_Y$ cross, or $\beta_X$ and $\beta_Y$ cross. Suppose further for a contradiction that $\rho_i = 1$ or $\rho_i \ge 3$ for some $3 \le i \le k-2$. From \eqref{eqn:slack_nonneg} we see that $\rho_1 = \rho_2 = \rho_{k-1} = \rho_k = 1$. Thus in fact $\alpha_X$ and $\alpha_Y$ cross, and $\beta_X$ and $\beta_Y$ cross.

    By \autoref{prop:extremal_properties} (v), there is a part $Z \in \Lambda$ such that $s(Y, Z) = 0$. By \autoref{lem:slack_eq_zero_iff}, $\alpha_Y$ and $\alpha_Z$ cross, and $\beta_Y$ and $\beta_Z$ cross. Since $s(X, Z) = 1/2$, the argument in the previous paragraph shows that either $\alpha_X$ and $\alpha_Z$ cross, or $\beta_X$ and $\beta_Z$ cross. In the first case, the arcs $\alpha_X, \alpha_Y, \alpha_Z$ form a $3$-crossing, giving the desired contradiction. The second case is similar.
\end{proof}

\begin{proof}[Proof of \autoref{prop:extremal_forbidden}]
    Let $A \in \Lambda$ denote the part containing $a$ and $b$. Similarly, let $X \in \Lambda$ denote the part containing $i$ and $j$, and let $Y \in \Lambda$ denote the part containing $k$ and $l$.

\begin{enumerate}[label=(\roman*)]
    \item Suppose $a < i < j = k < l < b$. Then $\{i, j, l\} \subseteq X$, so $\Type(A, X)$ has a part at least $3$. This contradicts \autoref{lem:type_le_2} (i).

    \item Suppose $a < i < j < k < l < b$. By part (i), we see that $X \neq Y$. We claim that either $j = \max X$ or $k = \min Y$. Suppose otherwise. Since $j \neq \max X$, there must be an arc $(j, j')$ with $j' > b$ by part (i). Similarly, since $k \neq \min Y$, there must be an arc $(k', k)$ with $k' < a$. Then there is a $3$-crossing, as the following diagram shows, which is a contradiction.
    
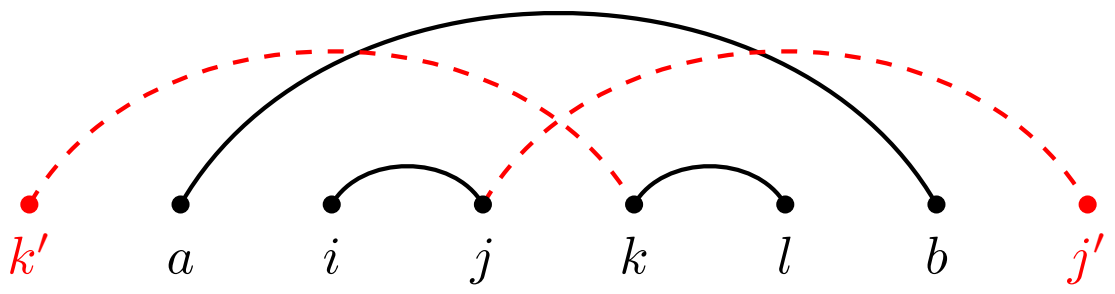
\begin{center}
        \begin{tikzpicture}
            \draw[thick] (1,0) to[out=60, in=120] (6,0);
            \draw[thick] (2,0) to[out=60, in=120] (3,0);
            \draw[thick] (4,0) to[out=60, in=120] (5,0);
            \draw[thick, red, dashed] (0,0) to[out=60, in=120] (4,0);
            \draw[thick, red, dashed] (3,0) to[out=60, in=120] (7,0);
            \draw (1,0) circle (1.5pt) [fill=black] node[lbl] {$a$};
            \draw (2,0) circle (1.5pt) [fill=black] node[lbl] {$i$};
            \draw (3,0) circle (1.5pt) [fill=black] node[lbl] {$j$};
            \draw (4,0) circle (1.5pt) [fill=black] node[lbl] {$k$};
            \draw (5,0) circle (1.5pt) [fill=black] node[lbl] {$l$};
            \draw (6,0) circle (1.5pt) [fill=black] node[lbl] {$b$};
            \draw (0,0) circle (1.5pt) [red, fill=red] node[lbl] {$k'$};
            \draw (7,0) circle (1.5pt) [red, fill=red] node[lbl] {$j'$};
        \end{tikzpicture}
    \end{center}
    By symmetry, we may suppose that $k = \min Y$. Then we see that $\Type(X, Y) = (2, 2, \ldots)$. By \autoref{lem:type_le_2}, the length of $\Type(X, Y)$ is at most $3$, so $m(X, Y) = 0$. By \autoref{lem:m_eq_0_implies_card_eq_2}, $\abs{X} = \abs{Y} = 2$ and $s(X, Y) = 1$. Also by \autoref{lem:m_eq_0_implies_card_eq_2}, $\abs{A} = 2$, and $s(A, X) = s(A, Y) = 1$. Pick $Z \in V(\Lambda)$ such that $s(A, Z) = s(X, Z) = s(Y, Z) = 0$. Then by \autoref{lem:slack_eq_zero_iff}, the first arc of $Z$ crosses the arcs of $A, X, Y$, but this is impossible.

    \item Suppose $a < i < k < j < l < b$. By \autoref{prop:extremal_properties} (vi) and part (i), $k = \min Y$. Similarly, $j = \max X$. Thus, $\Type(X, Y) = (\rho_1, 1, 1, \rho_4)$ for some $1 \le \rho_1, \rho_4 \le 2$. We see that $\rho_1$ and $\rho_4$ cannot both be $2$, otherwise $\abs{X} = \abs{Y} = 3$ are both odd, contradicting \autoref{prop:extremal_properties} (iii).

    By symmetry, we may assume that $\rho_1 = 1$. Thus, $X = \{i, j\}$. We see that $m(A, X) = 0$, so by \autoref{lem:m_eq_0_implies_card_eq_2}, $\abs{A} = 2$ and $s(A, X) = 1$, so $A = \{a, b\}$. If also $\rho_4 = 1$, then $s(A, Y) = 1$ and $s(X, Y) = 0$, but this contradicts the fact that $G(\Lambda)$ is complete bipartite. Thus $\rho_4 = 2$. We then have an arc $(l, p) \in \Arc(\Lambda)$ with $p > b$ by part (i). Then $Y = \{k, l, p\}$. Thus $\Lambda$ contains the following as a subdiagram of its standard representation:

    \tikzset{
        bg/.pic={
            \draw[thick] (1,0) to[out=60, in=120] (6,0);
            \draw[thick] (2,0) to[out=60, in=120] (4,0);
            \draw[thick] (3,0) to[out=60, in=120] (5,0);
            \draw[thick] (5,0) to[out=60, in=120] (7,0);
            \draw (1,0) circle (1.5pt) [fill=black] node[lbl] {$a$};
            \draw (2,0) circle (1.5pt) [fill=black] node[lbl] {$i$};
            \draw (3,0) circle (1.5pt) [fill=black] node[lbl] {$k$};
            \draw (4,0) circle (1.5pt) [fill=black] node[lbl] {$j$};
            \draw (5,0) circle (1.5pt) [fill=black] node[lbl] {$l$};
            \draw (6,0) circle (1.5pt) [fill=black] node[lbl] {$b$};
            \draw (7,0) circle (1.5pt) [fill=black] node[lbl] {$p$};
        }
    }
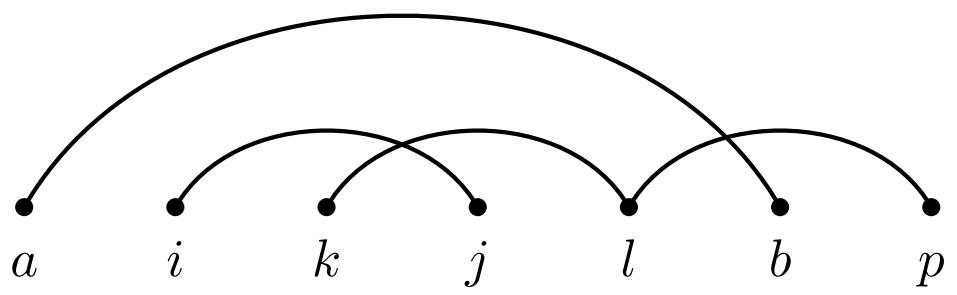
    \begin{center}
    \begin{tikzpicture}
        \pic {bg};
    \end{tikzpicture}
    \end{center}

    Now $\ell_\mathrm{even}(\Lambda) \ge 2$, so there exists $Z \in V(\Lambda)$ such that $s(A, Z) = s(X, Z) = 0$. By \autoref{lem:slack_eq_zero_iff}, the \emph{last} arc $(z_1, z_2)$ of $Z$ crosses arcs of both $A$ and $X$. The possible cases are shown in \autoref{fig:possible_positions}.

    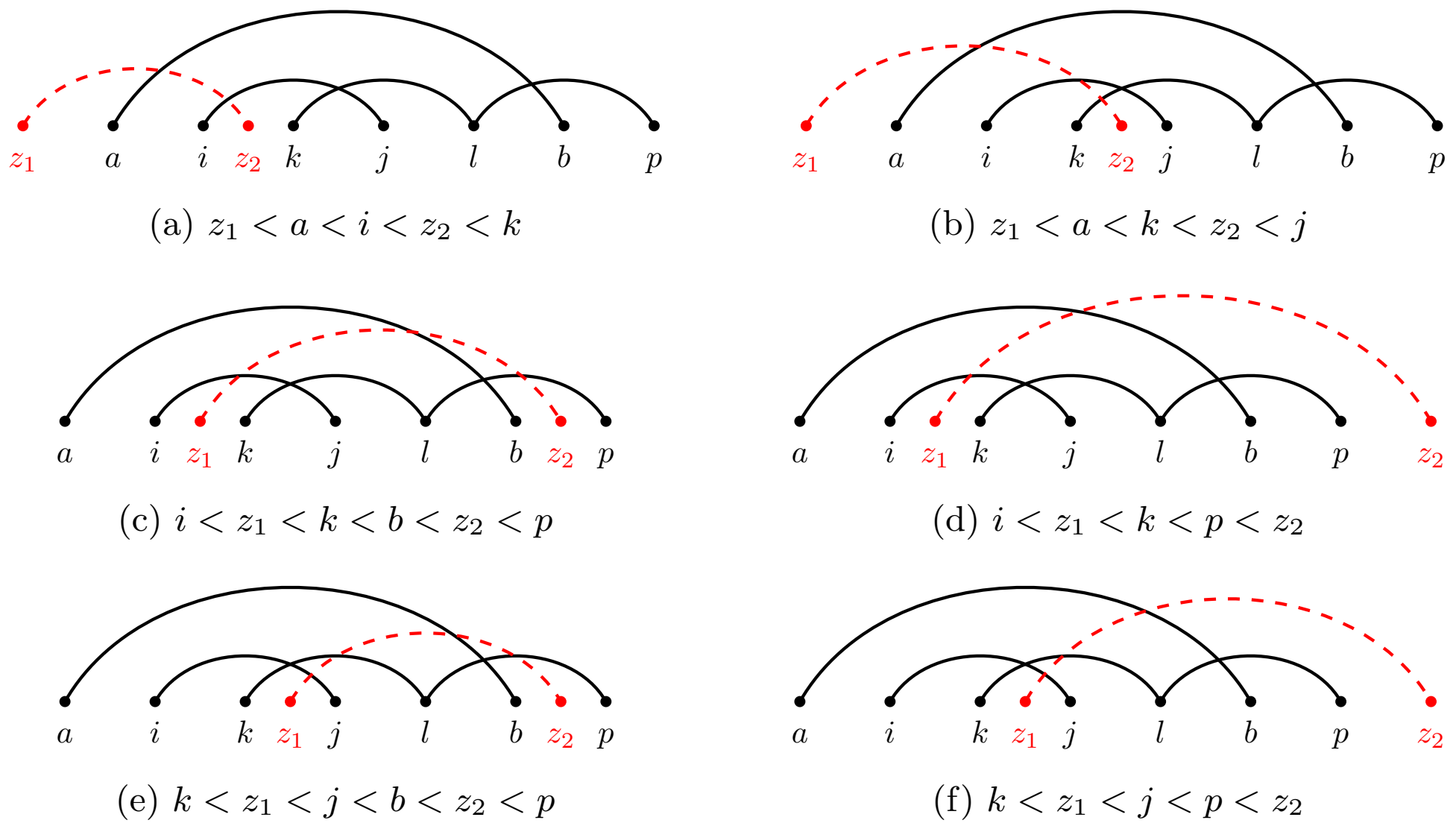
\begin{figure}[tbp]
        \centering
        \begin{subfigure}[t]{0.48\linewidth}
            \centering
            \begin{tikzpicture}[scale=0.8, transform shape]
                \pic {bg};
                \draw[thick, red, dashed] (0,0) to[out=60, in=120] (2.5,0);
                \draw (0,0) circle (1.5pt) [fill=red, color=red] node[lbl] {$z_1$};
                \draw (2.5,0) circle (1.5pt) [fill=red, color=red] node[lbl] {$z_2$};
            \end{tikzpicture}
            \caption*{(a) $z_1 < a < i < z_2 < k$}
        \end{subfigure}%
        \begin{subfigure}[t]{0.48\linewidth}
            \centering
            \begin{tikzpicture}[scale=0.8, transform shape]
                \pic {bg};
                \draw[thick, red, dashed] (0,0) to[out=60, in=120] (3.5,0);
                \draw (0,0) circle (1.5pt) [fill=red, color=red] node[lbl] {$z_1$};
                \draw (3.5,0) circle (1.5pt) [fill=red, color=red] node[lbl] {$z_2$};
            \end{tikzpicture}
            \caption*{(b) $z_1 < a < k < z_2 < j$}
        \end{subfigure}
        \begin{subfigure}[t]{0.48\linewidth}
            \centering
            \begin{tikzpicture}[scale=0.8, transform shape]
                \pic {bg};
                \draw[thick, red, dashed] (2.5,0) to[out=60, in=120] (6.5,0);
                \draw (2.5,0) circle (1.5pt) [fill=red, color=red] node[lbl] {$z_1$};
                \draw (6.5,0) circle (1.5pt) [fill=red, color=red] node[lbl] {$z_2$};
            \end{tikzpicture}
            \caption*{(c) $i < z_1 < k < b < z_2 < p$}
        \end{subfigure}%
        \begin{subfigure}[t]{0.48\linewidth}
            \centering
            \begin{tikzpicture}[scale=0.8, transform shape]
                \pic {bg};
                \draw[thick, red, dashed] (2.5,0) to[out=60, in=120] (8,0);
                \draw (2.5,0) circle (1.5pt) [fill=red, color=red] node[lbl] {$z_1$};
                \draw (8,0) circle (1.5pt) [fill=red, color=red] node[lbl] {$z_2$};
            \end{tikzpicture}
            \caption*{(d) $i < z_1 < k < p < z_2$}
        \end{subfigure}
        \begin{subfigure}[t]{0.48\linewidth}
            \centering
            \begin{tikzpicture}[scale=0.8, transform shape]
                \pic {bg};
                \draw[thick, red, dashed] (3.5,0) to[out=60, in=120] (6.5,0);
                \draw (3.5,0) circle (1.5pt) [fill=red, color=red] node[lbl] {$z_1$};
                \draw (6.5,0) circle (1.5pt) [fill=red, color=red] node[lbl] {$z_2$};
            \end{tikzpicture}
            \caption*{(e) $k < z_1 < j < b < z_2 < p$}
        \end{subfigure}%
        \begin{subfigure}[t]{0.48\linewidth}
            \centering
            \begin{tikzpicture}[scale=0.8, transform shape]
                \pic {bg};
                \draw[thick, red, dashed] (3.5,0) to[out=60, in=120] (8,0);
                \draw (3.5,0) circle (1.5pt) [fill=red, color=red] node[lbl] {$z_1$};
                \draw (8,0) circle (1.5pt) [fill=red, color=red] node[lbl] {$z_2$};
            \end{tikzpicture}
            \caption*{(f) $k < z_1 < j < p < z_2$}
        \end{subfigure}
        \caption{Possible positions of $(z_1, z_2)$.}
        \label{fig:possible_positions}
    \end{figure}

    Cases (b), (c), (e), and (f) each have $3$-crossings, so these cannot occur. For case (a), since $(z_1, z_2)$ is the last arc of $Z$, we see that $\Type(Y, Z)$ ends with a $3$, contradicting \autoref{lem:type_le_2}. Finally, in case (d), we see that $\Type(Y, Z)$ also contains a $3$, contradiction.

    \item Suppose $i < k < a < b < j < l$. By part (ii) and \autoref{prop:extremal_properties} (vi), $j = \max X$ and $k = \min Y$. From $3$-noncrossingness and part (i), we see that $A = \{a, b\}$. Then $m(A, X) = 0$, so by \autoref{lem:m_eq_0_implies_card_eq_2}, $\abs{X} = 2$, and $s(A, X) = 1$. Similarly, $\abs{Y} = 2$ and $s(A, Y) = 1$. Thus $X = \{i, j\}$ and $Y = \{k, l\}$, so $s(X, Y) = 0$, but this contradicts \autoref{prop:extremal_properties} (v). \qedhere
\end{enumerate}
\end{proof}

\section{Rainbows}\label{sec:rainbows}

Let $\Lambda \vdash [n]$. Nesting defines a partial ordering on $\Arc(\Lambda)$. More precisely, if $(i, j), (k, l) \in \Arc(\Lambda)$, we write $(k, l) < (i, j)$ if $i < k < l < j$. This gives a strict partial order $<$ on $\Arc(\Lambda)$, which we call the \emph{nesting order}. Let $\lessdot$ denote the covering relation with respect to the nesting order $<$.

\begin{proposition}\label{prop:covering_arcs_adjacent}
    Suppose $n \ge 8$. Let $\Lambda \vdash [n]$ be extremal. Let $(i, j), (k, l) \in \Arc(\Lambda)$ be such that $(k, l) \lessdot (i, j)$. Then $k = i + 1$ and $l = j - 1$.
\end{proposition}

\begin{definition}\label{def:rainbow}
    A maximal chain (in the sense of posets) in $\Arc(\Lambda)$ with respect to the nesting order is called a \emph{\rainbow} of $\Lambda$.
\end{definition}

Observe that by \autoref{prop:covering_arcs_adjacent}, rainbows partition the set of arcs $\Arc(\Lambda)$ of an extremal set partition $\Lambda$.

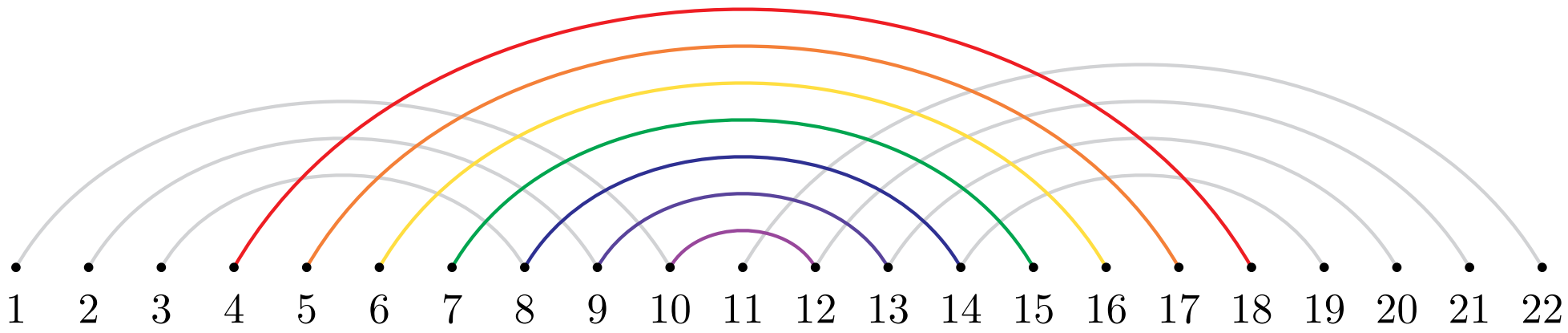
\begin{figure}[H]
    \vspace{-20pt}
    \centering
    \begin{tikzpicture}[scale=0.6]
        \draw[thick, Gray!40] (1,0) to[out=60, in=120] (10,0);
        \draw[thick, Gray!40] (2,0) to[out=60, in=120] (9,0);
        \draw[thick, Gray!40] (3,0) to[out=60, in=120] (8,0);
        \draw[thick, Gray!40] (11,0) to[out=60, in=120] (22,0);
        \draw[thick, Gray!40] (12,0) to[out=60, in=120] (21,0);
        \draw[thick, Gray!40] (13,0) to[out=60, in=120] (20,0);
        \draw[thick, Gray!40] (14,0) to[out=60, in=120] (19,0);
        \draw[thick, Red] (4,0) to[out=60, in=120] (18,0);
        \draw[thick, Orange] (5,0) to[out=60, in=120] (17,0);
        \draw[thick, Goldenrod] (6,0) to[out=60, in=120] (16,0);
        \draw[thick, Green] (7,0) to[out=60, in=120] (15,0);
        \draw[thick, Blue] (8,0) to[out=60, in=120] (14,0);
        \draw[thick, Violet] (9,0) to[out=60, in=120] (13,0);
        \draw[thick, Purple] (10,0) to[out=60, in=120] (12,0);
        \foreach \i in {1,...,22} {
            \draw (\i,0) circle (1.5pt) [fill=black] node[lbl] {$\i$};
        }
    \end{tikzpicture}
    \caption{An extremal set partition $\Lambda \vdash [22]$ with three rainbows, one of which is highlighted.}
    \label{fig:rainbow_example}
\end{figure}

\begin{proof}[Proof of \autoref{prop:covering_arcs_adjacent}]
    By symmetry, for the sake of contradiction we suppose that $i < k - 1$. Let $Z \in \Lambda$ be the part containing $k-1$. By \autoref{prop:extremal_forbidden} (i), (iii), (iv), and the assumption $(k, l) \lessdot (i, j)$, we see that $k-1 = \max Z$. Since $k-1$ is not a singleton, there is some $p$ such that $(p, k-1) \in \Arc(\Lambda)$. Then by \autoref{prop:extremal_forbidden} (ii), $p < i$.

    We claim that $k = \min Y$, where $Y \in \Lambda$ is the part containing $k$. Suppose otherwise, so that there is some $q$ with $(q, k) \in \Arc(\Lambda)$. By \autoref{prop:extremal_forbidden} (i) and $3$-noncrossingness of $\Lambda$, $q < p$. We see that $\Type(Y, Z) = (\ldots, 2, 2)$. By \autoref{lem:type_le_2} (iii), we see that the length of $\Type(Y, Z)$ is $3$, so $m(Y, Z) = 0$, but this contradicts \autoref{lem:m_eq_0_implies_card_eq_2} since $\{q, k, l\} \subseteq Y$.
    \begin{center}
        \begin{tikzpicture}
            \draw[thick] (2,0) to[out=60, in=120] (4,0);
            \draw[thick] (3,0) to[out=60, in=120] (7,0);
            \draw[thick] (5,0) to[out=60, in=120] (6,0);
            \draw[thick, red, dashed] (1,0) to[out=60, in=120] (5,0);
            \draw (2,0) circle (1.5pt) [fill=black] node[lbl] {$p$};
            \draw (3,0) circle (1.5pt) [fill=black] node[lbl] {$i$};
            \draw (4,0) circle (1.5pt) [fill=black] node[lbl] {$k-1$};
            \draw (5,0) circle (1.5pt) [fill=black] node[lbl] {$k$};
            \draw (6,0) circle (1.5pt) [fill=black] node[lbl] {$l$};
            \draw (7,0) circle (1.5pt) [fill=black] node[lbl] {$j$};
            \draw (1,0) circle (1.5pt) [red, fill=red] node[lbl] {$q$};
        \end{tikzpicture}
    \end{center}

    Let $\Lambda' \vdash [n]$ be the set partition obtained by adding the arc $(k-1, k)$ to $\Lambda$. Then $\abs{\Arc(\Lambda')} = \abs{\Arc(\Lambda)} + 1$, $m_\mathrm{odd}(\Lambda') = m_\mathrm{odd}(\Lambda)$, and $\Lambda'$ is $3$-noncrossing. This contradicts extremality of $\Lambda$.
\end{proof}

\section{Configuration of outer arcs}\label{sec:outer_arcs}

Throughout this section, we assume that $n \ge 8$ and that $\Lambda \vdash [n]$ is an extremal set partition.

\begin{definition}
    We call $\alpha \in \Arc(\Lambda)$ an \emph{outer arc} if it is maximal with respect to the nesting order.
\end{definition}

\begin{lemma}\label{lem:3_rainbows}
    $\Lambda$ has at least $3$ rainbows.
\end{lemma}
\begin{proof}
    Let $r$ denote the number of rainbows in $\Lambda$. If $r \le 2$, then each part of $\Lambda$ has size at most $3$, since arcs in any given part of $\Lambda$ lie in distinct rainbows. Then by \autoref{prop:extremal_properties},
    \begin{align*}
        n \le 2(\ell(\Lambda) - 1) + 3 = 2 \ell(\Lambda) + 1 \le 2 \left\lceil \frac{n}{3} \right\rceil + 1 \le 2 \cdot \frac{n+2}{3} + 1 = \frac{2}{3} n + \frac{7}{3},
    \end{align*}
    so $n \le 7$, contradiction.
\end{proof}

We next show that consecutive outer arcs of extremal set partitions cross.
\begin{lemma}\label{lem:sum_nu_lt_nu_sum}
    If $1 \le k \le n-2$, then $\nu(k+1) + \nu(n-k) < \nu(n)$.
\end{lemma}
\begin{proof}
    For $8 \le n \le 11$, this can be checked directly, so we assume $n \ge 12$. We compute that
    \begin{equation*}
        \frac{n(n+6)}{12} - \frac{(k+1)(k+7)}{12} - \frac{(n-k)(n-k+6)}{12} = \frac{2k(n-1-k) - 7}{12} \ge \frac{2(n-2) - 7}{12} \ge 1,
    \end{equation*}
    so
    \begin{equation*}
        \frac{(k+1)(k+7)}{12} + \frac{(n-k)(n-k+6)}{12} + 1 \le \frac{n(n+6)}{12}.
    \end{equation*}
    Taking floors on both sides gives the result.
\end{proof}

\begin{lemma}\label{lem:adjacent_outer_arcs_cross}
    Let $(a_1, b_1), (a_2, b_2)$ be outer arcs of $\Lambda$ such that $a_1 < a_2$, and there is no outer arc $(a, b)$ with $a_1 < a < a_2$. Then $a_1 < a_2 < b_1 < b_2$.
\end{lemma}
\begin{proof}
    First note that
    \begin{equation*}
        a_2 = \min \{ i \ge a_1 \mid \text{ there exists } j > b_1 \text{ such that } (i, j) \in \Arc(\Lambda) \}.
    \end{equation*}
    To show this, let $p$ denote the quantity on the right-hand side. Then $a_1 < p \le a_2$, since $a_2$ lies in the set above. Let $j > b_1$ be such that $(p, j) \in \Arc(\Lambda)$. Then $(p, j)$ is an outer arc; otherwise by \autoref{prop:covering_arcs_adjacent}, we have $(p-1, j+1) \in \Arc(\Lambda)$, contradicting the minimality of $p$. By our assumptions, we conclude that $a_2 = p$.

    Now suppose for a contradiction that $b_1 \le a_2$. We claim that there is an arc of $\Lambda$ either starting at $b_1$ or ending at $b_1 + 1$. If not, we add an arc $(b_1, b_1 + 1)$ as in the proof of \autoref{prop:covering_arcs_adjacent} to contradict extremality.

    If there is an arc ending at $b_1 + 1$, then $b_1 \le a_2$ and $(a_1, b_1)$ being an outer arc implies that the arc starts at $b_1$. Thus in either case, there is an arc starting at $b_1$, so $a_2 = b_1$. Let $\Lambda_1$ be the restriction of $\Lambda$ to $[1, a_2]$, and let $\Lambda_2$ be the restriction of $\Lambda$ to $[a_2, n]$. Then $\Lambda_1, \Lambda_2$ are still $3$-noncrossing, and there are no arcs both starting in $[1, a_2-1]$ and ending in $[a_2+1, n]$, so
    \begin{align*}
        \nu(n)
        &= \abs{\Arc(\Lambda)} + m_\mathrm{odd}(\Lambda) \\
        &= \abs{\Arc(\Lambda_1)} + m_\mathrm{odd}(\Lambda_1) + \abs{\Arc(\Lambda_2)} + m_\mathrm{odd}(\Lambda_2) \\
        &\le \nu(a_2) + \nu(n + 1 - a_2).
    \end{align*}
    This contradicts \autoref{lem:sum_nu_lt_nu_sum}.
\end{proof}

\begin{lemma}\label{lem:nested_under_outer}
    Let $(a_1, b_1), (a_2, b_2)$ be outer arcs of $\Lambda$ such that $a_1 < a_2 < b_1 < b_2$. Then
    \begin{enumerate}[label=(\roman*)]
        \item if $(i, j)$ is an arc nested under $(a_2, b_2)$, then $i \le b_1$;
        \item if $(i, j)$ is an arc nested under $(a_1, b_1)$, then $j \ge a_2$.
    \end{enumerate}
\end{lemma}
\begin{proof}
    (ii) follows from (i) by symmetry, so it suffices to prove (i). Let $(i, j)$ be an arc nested under $(a_2, b_2)$. Suppose for a contradiction that $i > b_1$. Then by \autoref{prop:covering_arcs_adjacent}, there are arcs $(b_1, d), (b_1+1, d-1) \in \Arc(\Lambda)$ for some $d < b_2$.
    \begin{figure}[H]
        \vspace{-15pt}
        \centering
        \begin{tikzpicture}
            \draw[thick] (1,0) to[out=60, in=120] (3,0);
            \draw[thick] (2,0) to[out=60, in=120] (8,0);
            \draw[thick] (3,0) to[out=60, in=120] (7,0);
            \draw[thick] (4,0) to[out=60, in=120] (6,0);
            \draw (1,0) circle (1.5pt) [fill=black] node[lbl] {$a_1$};
            \draw (2,0) circle (1.5pt) [fill=black] node[lbl] {$a_2$};
            \draw (3,0) circle (1.5pt) [fill=black] node[lbl] {$b_1$};
            \draw (4,0) circle (1.5pt) [fill=black] node[lbl] {$b_1+1$};
            \draw (5,0) node[lbl] {$\cdots$};
            \draw (6,0) circle (1.5pt) [fill=black] node[lbl] {$d-1$};
            \draw (7,0) circle (1.5pt) [fill=black] node[lbl] {$d$};
            \draw (8,0) circle (1.5pt) [fill=black] node[lbl] {$b_2$};
        \end{tikzpicture}
        \vspace{-10pt}
    \end{figure}
    Let $X, Y \in \Lambda$ be such that $\{a_1, b_1, d\} \subseteq X$ and $\{b_1+1, d-1\} \subseteq Y$. We claim that $b_1+1 = \min Y$. This follows from $3$-noncrossingness, \autoref{prop:extremal_forbidden} (i), and the assumption that $(a_1, b_1)$ is an outer arc.

    Now write $\Type(X, Y) = (\rho_1, \ldots, \rho_k)$. We see that $\rho_1 \ge 2$ and $\rho_2 = 2$, so by \autoref{lem:type_le_2} (iii), $k = 3$. Then $m(X, Y) = 0$, so by \autoref{lem:m_eq_0_implies_card_eq_2}, $\abs{X} = 2$, contradiction.
\end{proof}

\begin{lemma}\label{lem:outer_arcs_adjacent}
    Let $(a_1, b_1), (a_2, b_2), (a_3, b_3)$ be outer arcs of $\Lambda$ such that $a_1 < a_2 < b_1 < a_3 < b_2 < b_3$. Then $b_1 + 1 = a_3$.
\end{lemma}
\begin{proof}
    Suppose that $b_1 + 1 < a_3$. Then since $\Lambda$ does not contain singletons, there is an arc $\alpha \in \Arc(\Lambda)$ either starting or ending at $b_1+1$. By \autoref{lem:nested_under_outer}, $\alpha$ is not nested under $(a_2, b_2)$.
    
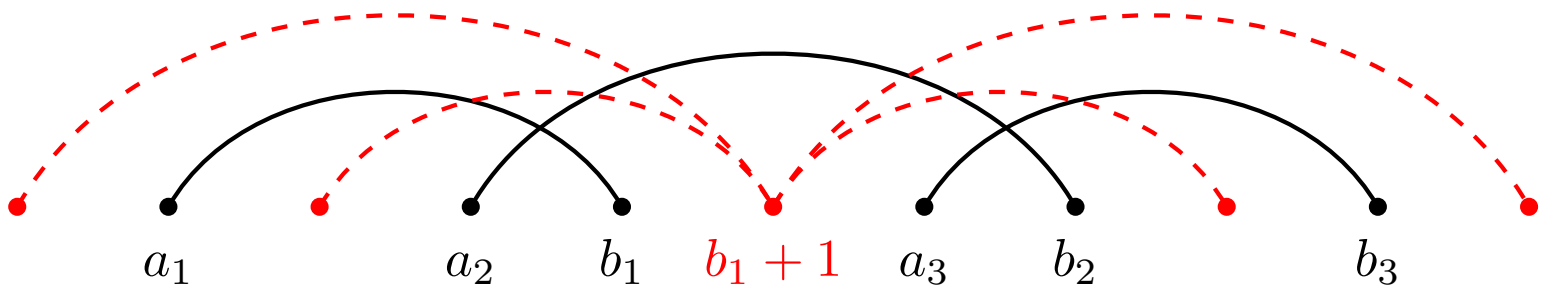
\begin{figure}[H]
        \vspace{-15pt}
        \centering
        \begin{tikzpicture}
            \draw[thick] (0,0) to[out=60, in=120] (3,0);
            \draw[thick] (2,0) to[out=60, in=120] (6,0);
            \draw[thick] (5,0) to[out=60, in=120] (8,0);
            \draw[thick, red, dashed] (-1,0) to[out=60, in=120] (4,0);
            \draw[thick, red, dashed] (1,0) to[out=60, in=120] (4,0);
            \draw[thick, red, dashed] (4,0) to[out=60, in=120] (7,0);
            \draw[thick, red, dashed] (4,0) to[out=60, in=120] (9,0);
            \draw (0,0) circle (1.5pt) [fill=black] node[lbl] {$a_1$};
            \draw (2,0) circle (1.5pt) [fill=black] node[lbl] {$a_2$};
            \draw (3,0) circle (1.5pt) [fill=black] node[lbl] {$b_1$};
            \draw (4,0) circle (1.5pt) [red, fill=red] node[lbl] {$b_1+1$};
            \draw (5,0) circle (1.5pt) [fill=black] node[lbl] {$a_3$};
            \draw (6,0) circle (1.5pt) [fill=black] node[lbl] {$b_2$};
            \draw (8,0) circle (1.5pt) [fill=black] node[lbl] {$b_3$};
            \draw (-1,0) circle (1.5pt) [red, fill=red] node[lbl] {};
            \draw (1,0) circle (1.5pt) [red, fill=red] node[lbl] {};
            \draw (7,0) circle (1.5pt) [red, fill=red] node[lbl] {};
            \draw (9,0) circle (1.5pt) [red, fill=red] node[lbl] {};
        \end{tikzpicture}
        \vspace{-10pt}
    \end{figure}
    By $3$-noncrossingness and the assumption that $(a_1, b_1)$ and $(a_3, b_3)$ are outer arcs, we see that there cannot exist such an arc $\alpha$.
\end{proof}

\begin{remark}
    The hypothesis $a_1 < a_2 < b_1 < a_3 < b_2 < b_3$ is equivalent to the assertion that $(a_1, b_1)$, $(a_2, b_2)$, $(a_3, b_3)$ are consecutive outer arcs, by \autoref{lem:adjacent_outer_arcs_cross}, $3$-noncrossingness, and \autoref{prop:extremal_properties} (vi).
\end{remark}

\begin{lemma}\label{lem:arcs_in_outer_arcs}
    Let $(a_1, b_1), \ldots, (a_r, b_r)$ be the outer arcs of $\Lambda$, ordered so that $a_1 < a_2 < \cdots < a_r$. Let $(i, j) \in \Arc(\Lambda)$. Then there is a unique $1 \le k \le r$ such that the following equivalent conditions hold:
    \begin{enumerate}[label=(\roman*)]
        \item $a_k \le i < a_{k+1}$;
        \item $b_{k-1} < j \le b_k$;
        \item $a_k \le i < j \le b_k$,
    \end{enumerate}
    where we set $a_{r+1} = n$ and $b_0 = 1$. If the above conditions hold, then $i - a_k = b_k - j$.
\end{lemma}

\begin{remark}
    In the above setting, \autoref{prop:extremal_properties} (i) implies that $a_1 = 1$ and $b_r = n$.
\end{remark}

\begin{proof}[Proof of \autoref{lem:arcs_in_outer_arcs}]
    We first prove that for a fixed $1 \le k \le r$, (i)--(iii) are equivalent.

    \noindent (i) $\Rightarrow$ (iii): For $k=r$, this is clear, so suppose $1 \le k \le r-1$. If $a_k \le i < a_{k+1}$, then $j > b_k$ would contradict the assumption that $(a_k, b_k)$ and $(a_{k+1}, b_{k+1})$ are consecutive outer arcs.

    \noindent (iii) $\Rightarrow$ (i): If $a_k \le i < j \le b_k$, then $i \ge a_{k+1}$ would contradict \autoref{prop:extremal_forbidden} (iv).

    \noindent (ii) $\Leftrightarrow$ (iii): This follows from the above by symmetry.

    By the definition of outer arcs, there is $k$ such that (iii) is satisfied. Uniqueness of $k$ is clear from (i). Finally, by \autoref{prop:covering_arcs_adjacent}, we have $i - a_k = b_k - j$.
\end{proof}

The next lemma shows that the set of outer arcs of an extremal set partition $\Lambda \vdash [n]$ determines $\Lambda$.

\begin{lemma}\label{lem:extremal_determined_by_outer_arcs}
    Let $(a_1, b_1), \ldots, (a_r, b_r)$ be the outer arcs of $\Lambda$, ordered so that $a_1 < a_2 < \cdots < a_r$. Set $a_{r+1} = n$ and $b_0 = 1$ as before. Then for $1 \le k \le r$, there are exactly $\min(a_{k+1} - a_k, b_k - b_{k-1})$ arcs in the rainbow containing $(a_k, b_k)$. Thus,
    \begin{equation*}
        \Arc(\Lambda) = \bigcup_{k=1}^r \left\{(a_k + i, b_k - i) \mid 0 \le i < \min(a_{k+1} - a_k, b_k - b_{k-1}) \right\}.
    \end{equation*}
\end{lemma}

\begin{remark}
    For $k = 1$, \autoref{lem:adjacent_outer_arcs_cross} implies that $a_2 - a_1 < b_1 - b_0$. Similarly for $k=r$, $a_{r+1} - a_r > b_r - b_{r-1}$.
\end{remark}

\begin{proof}[Proof of \autoref{lem:extremal_determined_by_outer_arcs}]
    First suppose that $2 \le k \le r-1$. By \autoref{lem:arcs_in_outer_arcs}, there are at most $p = \min(a_{k+1} - a_k, b_k - b_{k-1})$ arcs in the rainbow containing $(a_k, b_k)$. To show that there are exactly $p$ arcs in the rainbow, it suffices to show that $(a_k + p - 1, b_k - p + 1) \in \Arc(\Lambda)$.
    We have $a_k + p - 1 < a_{k+1}$ and $b_{k-1} < b_k - p + 1$, so by \autoref{lem:outer_arcs_adjacent},
    \begin{equation*}
        a_k + p - 1 \le b_{k-1} < b_{k-1} + 1 = a_{k+1} \le b_k - p + 1.
    \end{equation*}

    Suppose that $(a_k + p - 1, b_k - p + 1)$ is not an arc. Then by \autoref{lem:arcs_in_outer_arcs}, there cannot be arcs starting at $a_k + p - 1$ or ending at $b_k - p + 1$, so we can add the arc $(a_k + p - 1, b_k - p + 1)$ resulting in a set partition that is still $3$-noncrossing and without $2$-chains, contradicting extremality.

    Now suppose that $k = 1$. By \autoref{lem:arcs_in_outer_arcs}, there are at most $p = a_2 - a_1$ arcs in the rainbow containing $(a_1, b_1)$. It suffices to show that there is an arc starting at $a_2 - 1$. Suppose there is no such arc. Then there is an arc ending at $a_2 - 1$, say $(c, a_2 - 1) \in \Arc(\Lambda)$. We have $1 = a_1 < c < a_2 - 1 < a_2 < b_1$, contradicting \autoref{lem:nested_under_outer} (ii).
    \begin{figure}[H]
        \vspace{-15pt}
        \centering
        \begin{tikzpicture}
            \draw[thick] (1,0) to[out=60, in=120] (5,0);
            \draw[thick] (2,0) to[out=60, in=120] (3,0);
            \draw[thick] (4,0) to[out=60, in=120] (7,0);
            \draw (1,0) circle (1.5pt) [fill=black] node[lbl] {$a_1$};
            \draw (2,0) circle (1.5pt) [fill=black] node[lbl] {$c$};
            \draw (3,0) circle (1.5pt) [fill=black] node[lbl] {$a_2 - 1$};
            \draw (4,0) circle (1.5pt) [fill=black] node[lbl] {$a_2$};
            \draw (5,0) circle (1.5pt) [fill=black] node[lbl] {$b_1$};
            \draw (7,0) circle (1.5pt) [fill=black] node[lbl] {$b_2$};
        \end{tikzpicture}
        \vspace{-10pt}
    \end{figure}
    The case $k = r$ is similar.
\end{proof}

\section{Parameterizing extremal set partitions}\label{sec:extremal_parameterization}

In this section, we continue to assume that $n \ge 8$.

\begin{proposition}\label{prop:composition_of_extremal}
    Let $\Lambda \vdash [n]$ be an extremal set partition. Then there exists a unique composition $\lambda = (\lambda_1, \ldots, \lambda_{r+1}) \vDash n$ with $r \ge 3$ such that
    \begin{equation}\label{eqn:arc_comp}
        \Arc(\Lambda) = \bigcup_{k=1}^{r} \left\{(\lambda_1 + \cdots + \lambda_{k-1} + 1 + i, \lambda_1 + \cdots + \lambda_{k+1} - i) \mid 0 \le i < \mu_k \right\},
    \end{equation}
    where for $1 \le k \le r$, we set
    \begin{equation}\label{eqn:mu_k_def}
        \mu_k = \min(\lambda_k, \lambda_{k+1}).
    \end{equation}
    Moreover, $\lambda_1 \le \lambda_2$ and $\lambda_r \ge \lambda_{r+1}$.
\end{proposition}
\begin{proof}
    Let $(a_1, b_1), \ldots, (a_r, b_r) \in \Arc(\Lambda)$ be the outer arcs of $\Lambda$, ordered so that $a_1 < a_2 < \cdots < a_r$. By \autoref{lem:3_rainbows}, we have $r \ge 3$. Set
    \begin{equation*}
        \lambda_k = \begin{cases}
            a_2 - a_1 & \text{if } k = 1, \\
            b_{k-1} - a_k + 1 & \text{if } 2 \le k \le r, \\
            b_r - b_{r-1} & \text{if } k = r+1.
        \end{cases}
    \end{equation*}
    By \autoref{lem:extremal_determined_by_outer_arcs}, we have $(a_2 - 1, b_1 - \lambda_1 + 1) \in \Arc(\Lambda)$, so $a_2 - 1 \le b_1 - \lambda_1$. This implies $\lambda_1 \le b_1 - a_2 + 1 = \lambda_2$. Similarly, $\lambda_r \ge \lambda_{r+1}$.

    For $1 \le k \le r-1$, we have $\lambda_k = a_{k+1} - a_k$. For $k=1$, this is by definition, and for $2 \le k \le r-1$, this follows from \autoref{lem:outer_arcs_adjacent}. Together with $a_1 = 1$, it follows that for $1 \le k \le r$,
    \begin{equation*}
        \lambda_1 + \cdots + \lambda_{k-1} + 1 = a_k.
    \end{equation*}
    Similarly, for $3 \le k \le r+1$, we have $\lambda_k = b_{k-1} - b_{k-2}$. It follows that for $1 \le k \le r$,
    \begin{align*}
        \lambda_1 + \cdots + \lambda_{k+1}
        &= \lambda_1 + \lambda_2 + (\lambda_3 + \cdots + \lambda_{k+1}) \\
        &= (a_3 - 1) + (b_k - b_1) = b_k.
    \end{align*}
    Now the equality \eqref{eqn:arc_comp} follows from \autoref{lem:extremal_determined_by_outer_arcs}.

    It is easy to see that the $\lambda_k$ are positive. Moreover, $\sum_{k=1}^{r+1} \lambda_k = b_r = n$, so $\lambda$ is indeed a composition of $n$.

    From \eqref{eqn:arc_comp}, we can read off the set of outer arcs as
    \begin{equation*}
        (\lambda_1 + \cdots + \lambda_{k-1} + 1, \lambda_1 + \cdots + \lambda_{k+1}) \qquad \text{for } 1 \le k \le r.
    \end{equation*}
    Since $r \ge 3$, we can recover $\lambda$ from the set of outer arcs of $\Lambda$. This proves uniqueness.
\end{proof}

\begin{remark}
    In the above proposition, we in fact have $\lambda_1 < \lambda_2$. To show this, suppose that $\lambda_1 = \lambda_2$. Then $(\lambda_1, \lambda_1 + 1) \in \Arc(\Lambda)$, and there is no arc ending in $\lambda_1$. Let $\Lambda' \vdash [n-1]$ be obtained by removing this arc and also $\lambda_1$. $\Lambda'$ is still $3$-noncrossing, and furthermore
    \begin{equation*}
        \nu(n) - 1 = \abs{\Arc(\Lambda')} + m_\mathrm{odd}(\Lambda') \le \nu(n-1).
    \end{equation*}
    Taking $k=1$ in \autoref{lem:sum_nu_lt_nu_sum}, we get $\nu(n-1) < \nu(n) - 1$, contradiction.
\end{remark}

For an extremal set partition $\Lambda \vdash [n]$, we let $\lambda_\Lambda$ denote the composition for $\Lambda$ in \autoref{prop:composition_of_extremal}.

\begin{lemma}\label{lem:Lambda_lambda_prop_def}
    Let $\lambda = (\lambda_1, \ldots, \lambda_{r+1}) \vDash n$ be a composition of length $r + 1$. Then there is a unique set partition $\Lambda_\lambda \vdash [n]$ with its set of arcs given by \eqref{eqn:arc_comp}. Moreover, $\Lambda_\lambda$ is $3$-noncrossing and all maximal chains in $\Lambda_\lambda$ have length $1$.
\end{lemma}
\begin{proof}
    It suffices to show that the left endpoints in the right-hand side of \eqref{eqn:arc_comp} are distinct, and similarly for the right endpoints. This is easy to check.

    Note that $\Lambda_\lambda$ consists of precisely $r$ rainbows, namely
    \begin{equation*}
        R_k = \left\{(\lambda_1 + \cdots + \lambda_{k-1} + 1 + i, \lambda_1 + \cdots + \lambda_{k+1} - i) \mid 0 \le i < \mu_k \right\}
    \end{equation*}
    for $1 \le k \le r$.

    Note that if two arcs cross, then they must lie in adjacent rainbows $R_k$ and $R_{k+1}$ for some $1 \le k \le r-1$. This implies that $\Lambda_\lambda$ is $3$-noncrossing. Suppose we have a $2$-chain $1 \le i_0 < i_1 < i_2 < i_3 < i_4 \le n$. Then $(i_0, i_2) \in R_k$, $(i_1, i_3) \in R_{k+1}$, and $(i_2, i_4) \in R_{k+2}$ for some $1 \le k \le r-2$.

    Since $(i_0, i_2) \in R_k$, we have $i_2 \le \lambda_1 + \cdots + \lambda_{k+1}$. Since $(i_2, i_4) \in R_{k+2}$, we have $i_2 \ge \lambda_1 + \cdots + \lambda_{k+1} + 1$, contradiction. Thus $\Lambda_\lambda$ does not have $2$-chains, so maximal chains have length $1$.
\end{proof}

\begin{lemma}\label{lem:arc_m_of_lambda}
    Let $\lambda = (\lambda_1, \ldots, \lambda_{r+1}) \vDash n$ be a composition of length $r + 1$, and let $\Lambda = \Lambda_\lambda$. Then
    \begin{equation*}
        \abs{\Arc(\Lambda)} = \sum_{k=1}^r \mu_k, \qquad\text{and}\qquad
        m_\mathrm{odd}(\Lambda) = m(\Lambda) = \sum_{k=2}^r \left(\mu_{k-1} \mu_k - \binom{\nu_k + 1}{2}\right),
    \end{equation*}
    where $\mu_k$ is as defined in \eqref{eqn:mu_k_def}, and for $2 \le k \le r$, we set
    \begin{equation}\label{eqn:nu_k_def}
        \nu_k = \mu_{k-1} + \mu_k - \lambda_k.
    \end{equation}
    Here, our convention is that $\binom{a}{2} = 0$ if $a < 0$.
\end{lemma}
\begin{proof}
    The formula for $\abs{\Arc(\Lambda)}$ is clear from \eqref{eqn:arc_comp}. By \autoref{lem:Lambda_lambda_prop_def}, $m_\mathrm{odd}(\Lambda) = m(\Lambda)$, and this is equal to the number of crossings in $\Lambda$. By the proof of \autoref{lem:Lambda_lambda_prop_def}, it suffices to count the number of crossings between arcs of the rainbows $R_{k-1}$ and $R_k$ for $2 \le k \le r$.

    We have to count the number of pairs $(i, j)$ such that $0 \le i < \mu_{k-1}$, $0 \le j < \mu_k$, and $\lambda_1 + \cdots + \lambda_{k-1} + 1 + j < \lambda_1 + \cdots + \lambda_k - i$. Equivalently, $1 \le i+1 \le \mu_{k-1}$, $1 \le j+1 \le \mu_k$, and $(i+1)+(j+1) \le \lambda_k$. Using $\lambda_k \ge \mu_{k-1}, \mu_k$, it is easy to show that the number of such pairs is precisely $\mu_{k-1} \mu_k - \binom{\nu_k + 1}{2}$, as required.
\end{proof}

\begin{lemma}\label{lem:identity_comp}
    Let $(\mu_k)_{1 \le k \le r}$ and $(\nu_k)_{2 \le k \le r}$ be two sequences of nonnegative integers. Set
    \begin{gather*}
        M_1 = \sum_{\substack{1 \le k \le r \\ k \text{ odd}}} \mu_k,
        \qquad M_2 = \sum_{\substack{1 \le k \le r \\ k \text{ even}}} \mu_k,
        \qquad N = \sum_{k=2}^r \nu_k,
        \qquad \overline{N} = \sum_{k=2}^r (-1)^k \nu_k, \\
        D_1 = M_1 - N,
        \qquad D_2 = M_2 - N,
        \qquad M = M_1 + M_2,
        \qquad n = 2M - N,
    \end{gather*}
    and $q(x, y) = x^2 - xy + y^2$. Then
    \begin{multline*}
        n(n+6) - 12 \left\{ \sum_{k=1}^r \mu_k + \sum_{k=2}^r \left( \mu_{k-1} \mu_k - \binom{\nu_k + 1}{2} \right) \right\} \\
        = 4 q(D_1, D_2) + 3 \overline{N}^2 + 12 \sum_{\substack{2 \le j < k \le r \\ j \equiv k \pmod{2}}} \left(\mu_{j-1} \mu_k - \nu_j \nu_k\right) .
    \end{multline*}
\end{lemma}
\begin{proof}
    We compute that
    \begin{equation*}
        4q(D_1, D_2)
        = (2M - N)^2 - 12 M_1 M_2 + 3N^2
        = n^2 - 12 M_1 M_2 + 3N^2,
    \end{equation*}
    \begin{align*}
        M_1 M_2
        &= \sum_{\substack{1 \le j < k \le r \\ j \not\equiv k \pmod{2}}} \mu_j \mu_k
        = \sum_{\substack{1 \le j-1 < k \le r \\ j \equiv k \pmod{2}}} \mu_{j-1} \mu_k
        = \sum_{\substack{2 \le j \le k \le r \\ j \equiv k \pmod{2}}} \mu_{j-1} \mu_k \\
        &= \sum_{\substack{2 \le j < k \le r \\ j \equiv k \pmod{2}}} \mu_{j-1} \mu_k + \sum_{k=2}^r \mu_{k-1} \mu_k,
    \end{align*}
    and
    \begin{align*}
        3(N^2 + \overline{N}^2) - 12 \sum_{k=2}^r \binom{\nu_k + 1}{2}
        &= 6 \sum_{k=2}^r \nu_k^2 + 12 \sum_{\substack{2 \le j < k \le r \\ j \equiv k \pmod{2}}} \nu_j \nu_k - 6 \sum_{k=2}^r \nu_k^2 - 6 \sum_{k=2}^r \nu_k \\
        &= - 6 N + 12 \sum_{\substack{2 \le j < k \le r \\ j \equiv k \pmod{2}}} \nu_j \nu_k \\
        &= 6 n - 12 M + 12 \sum_{\substack{2 \le j < k \le r \\ j \equiv k \pmod{2}}} \nu_j \nu_k .
    \end{align*}
    Combining these gives the result.
\end{proof}

\begin{lemma}\label{lem:nu_eq_mu}
    Let $\Lambda \vdash [n]$ be an extremal set partition and let $\lambda = \lambda_\Lambda \vDash n$. Write $\lambda = (\lambda_1, \ldots, \lambda_{r+1})$. Let $(\mu_k), (\nu_k)$ be as defined in equations \eqref{eqn:mu_k_def} and \eqref{eqn:nu_k_def}. Then
    \begin{alignat*}{3}
        \nu_j &= \mu_{j-1} &&\qquad \text{for } 2 \le j \le r-2, \\
        \nu_k &= \mu_k &&\qquad \text{for } 4 \le k \le r.
    \end{alignat*}
\end{lemma}

\begin{proof}
    We first show that $n = 2M - N$. Indeed, summing both sides of \eqref{eqn:nu_k_def}, we get
    \begin{equation*}
        \sum_{k=2}^r \nu_k = \sum_{k=1}^{r-1} \mu_k + \sum_{k=2}^r \mu_k - \sum_{k=2}^r \lambda_k,
    \end{equation*}
    so
    \begin{equation*}
        N = 2M - \mu_1 - \mu_r - \sum_{k=2}^r \lambda_k = 2M - \sum_{k=1}^{r+1} \lambda_k = 2M - n,
    \end{equation*}
    as claimed.

    Next, we check that $\nu_k \ge 0$ for $2 \le k \le r$. Indeed, if $\nu_k < 0$, then $\mu_{k-1} + \mu_k < \lambda_k$, so $\lambda_1 + \cdots + \lambda_{k-1} + 1 + \mu_k$ would be a singleton.

    Now by \autoref{lem:arc_m_of_lambda} and \autoref{lem:identity_comp},
    \begin{equation}\label{eqn:identity_comp_2}
        n(n+6) - 12 \left(\abs{\Arc(\Lambda)} + m_\mathrm{odd}(\Lambda)\right)
        = 4 q(D_1, D_2) + 3 \overline{N}^2 + 12 \sum_{\substack{2 \le j < k \le r \\ j \equiv k \pmod{2}}} \left(\mu_{j-1} \mu_k - \nu_j \nu_k\right) .
    \end{equation}
    Note that $q$ is a positive-definite quadratic form. We claim that for $2 \le k \le r$, we have $\mu_{k-1}, \mu_k \ge \nu_k = \mu_{k-1} + \mu_k - \lambda_k$. This is equivalent to $\mu_{k-1}, \mu_k \le \lambda_k$, which is true by definition. This shows that the summands above are all nonnegative.

    Since $\Lambda$ is extremal, we must have $\mu_{j-1} \mu_k = \nu_j \nu_k$ for $2 \le j < k \le r$ with $j \equiv k \pmod{2}$. Note that $\mu_{j-1}, \mu_k \neq 0$, so $\nu_j, \nu_k \neq 0$ as well. Thus in this case, $\mu_{j-1} = \nu_j$ and $\mu_k = \nu_k$. In particular, taking $k = j+2$ and $j = k-2$ respectively gives the claims.
\end{proof}

\begin{lemma}\label{lem:at_most_4_rainbows}
    An extremal set partition $\Lambda \vdash [n]$ has at most $4$ rainbows.
\end{lemma}
\begin{proof}
    Let $\lambda = \lambda_\Lambda \vDash n$ and write $\lambda = (\lambda_1, \ldots, \lambda_{r+1})$. By \eqref{eqn:identity_comp_2}, we have $q(M_1 - N, M_2 - N) \le 1$. This implies $\abs{M_2 - N} \le 1$.

    We compute by \autoref{lem:nu_eq_mu},
    \begin{equation*}
        N
        = \sum_{k=2}^r \nu_k
        = \nu_2 + \nu_3 + \sum_{\substack{4 \le k \le r \\ k \text{ even}}} \nu_k + \sum_{\substack{5 \le k \le r \\ k \text{ odd}}} \nu_k
        = \nu_2 + \nu_3 + \sum_{\substack{4 \le k \le r \\ k \text{ even}}} \mu_k + \sum_{\substack{5 \le k \le r \\ k \text{ odd}}} \nu_k,
    \end{equation*}
    so
    \begin{equation*}
        N - M_2 = \nu_2 + (\nu_3 - \mu_2) + \sum_{\substack{5 \le k \le r \\ k \text{ odd}}} \nu_k.
    \end{equation*}
    If $r \ge 5$, then \autoref{lem:nu_eq_mu} gives $\nu_3 = \mu_2$, and
    \begin{equation*}
        N - M_2 = \nu_2 + \sum_{\substack{5 \le k \le r \\ k \text{ odd}}} \nu_k \ge \nu_2 + \nu_5 = \mu_1 + \mu_5 \ge 2,
    \end{equation*}
    contradiction.
\end{proof}

\begin{remark}
    It follows from the previous lemma that each part of an extremal set partition $\Lambda$ has cardinality at most $5$, since as noted in the proof of \autoref{lem:3_rainbows}, arcs of a given part lie in distinct rainbows.
\end{remark}

\begin{lemma}\label{lem:weak_comp_of_extremal}
    Let $\Lambda \vdash [n]$ be an extremal set partition. Then there is a unique weak composition $\lambda = (\lambda_1, \lambda_2, \lambda_3, \lambda_4, \lambda_5) \vDash n$ of length $5$ such that the following hold:
    \begin{enumerate}[label=(P\arabic*)]
        \item $0 \le \lambda_1 \le \lambda_2 \le \lambda_3 \ge \lambda_4 \ge \lambda_5 \ge 0$;\label{item:P1}
        \item $\lambda_1 = 0$ implies $\lambda_3 > \lambda_4$; and\label{item:P2}
        \item $\Arc(\Lambda)$ is given by \eqref{eqn:arc_comp}.\label{item:P3}
    \end{enumerate}
\end{lemma}
\begin{proof}
    We first show existence. Let $r$ denote the number of rainbows of $\Lambda$, so $3 \le r \le 4$.

    If $r = 4$, then we take $\lambda$ to be the composition as given by \autoref{prop:composition_of_extremal}. By \autoref{lem:nu_eq_mu}, $\nu_2 = \mu_1$ and $\nu_4 = \mu_4$. This implies $\lambda_2 \le \lambda_3$ and $\lambda_3 \ge \lambda_4$ respectively. If $r = 3$, write $\lambda_\Lambda = (\lambda'_1, \lambda'_2, \lambda'_3, \lambda'_4)$ for the composition given by \autoref{prop:composition_of_extremal}. If $\lambda_2' \le \lambda_3'$, we take $\lambda = (\lambda'_1, \lambda'_2, \lambda'_3, \lambda'_4, 0)$. Otherwise if $\lambda_2' > \lambda_3'$, we take $\lambda = (0, \lambda'_1, \lambda'_2, \lambda'_3, \lambda'_4)$. In either case, it is easy to check that \ref{item:P1}--\ref{item:P3} hold.

    For uniqueness, note that by (P3), the number of nonzero entries of $\lambda$ is $r + 1$. If $\lambda_1, \lambda_5 \neq 0$, then uniqueness follows from \autoref{prop:composition_of_extremal}. Otherwise exactly one of $\lambda_1 = 0$ or $\lambda_5 = 0$ holds. Removing the zero from $\lambda$ gives $\lambda_\Lambda$, so $\lambda$ must be $\lambda_\Lambda$ with a $0$ inserted in front or at the end. Conditions \ref{item:P1} and \ref{item:P2} uniquely determine the position of the $0$.
\end{proof}

\begin{lemma}\label{lem:param_v1}
    Let $\Lambda \vdash [n]$ be an extremal set partition. Let $\lambda = (\lambda_1, \lambda_2, \lambda_3, \lambda_4, \lambda_5) \vDash n$ be the weak composition of \autoref{lem:weak_comp_of_extremal}. Let $D_1, D_2, \overline{N}$ be as defined in \autoref{lem:identity_comp}, with respect to $\lambda$. Then
    \begin{align*}
        \lambda_3 &= \frac{1}{3}\left(n + D_1 + D_2\right), \\
        \lambda_5 &= \frac{1}{2}(n + \overline{N}) - \lambda_1 - \lambda_3, \\
        \lambda_2 &= \lambda_3 - \lambda_5 - D_1, \\
        \lambda_4 &= \lambda_3 - \lambda_1 - D_2.
    \end{align*}
    Moreover,
    \begin{enumerate}[label=(\roman*)]
        \item if $n \equiv 0 \pmod{3}$, then $D_1 = D_2 = 0$;
        \item if $n \equiv 1 \pmod{3}$, then $(D_1, D_2) \in \{(-1, 0), (0, -1), (1, 1)\}$;
        \item if $n \equiv 2 \pmod{3}$, then $(D_1, D_2) \in \{(1, 0), (0, 1), (-1, -1)\}$;
        \item if $n \equiv 0 \pmod{2}$, then $\overline{N} = 0$;
        \item if $n \equiv 1 \pmod{2}$, then $\overline{N} \in \{-1, 1\}$.
    \end{enumerate}
\end{lemma}
\begin{proof}
    From \ref{item:P1}, we have that
    \begin{gather*}
        \mu_1 = \lambda_1,
        \qquad \mu_2 = \lambda_2,
        \qquad \mu_3 = \lambda_4,
        \qquad \mu_4 = \lambda_5,\\
        \nu_2 = \lambda_1,
        \qquad \nu_3 = \lambda_2 - \lambda_3 + \lambda_4,
        \qquad \nu_4 = \lambda_5.
    \end{gather*}
    Thus,
    \begin{gather*}
        N = \lambda_1 + \lambda_2 - \lambda_3 + \lambda_4 + \lambda_5,
        \qquad \overline{N} = \lambda_1 - \lambda_2 + \lambda_3 - \lambda_4 + \lambda_5, \\
        M_1 = \lambda_1 + \lambda_4,
        \qquad M_2 = \lambda_2 + \lambda_5,
        \qquad D_1 = -\lambda_2 + \lambda_3 - \lambda_5,
        \qquad D_2 = -\lambda_1 + \lambda_3 - \lambda_4.
    \end{gather*}
    From $n = \lambda_1 + \lambda_2 + \lambda_3 + \lambda_4 + \lambda_5$, we get $n + D_1 + D_2 = 3 \lambda_3$ and $n + \overline{N} = 2(\lambda_1 + \lambda_3 + \lambda_5)$, which gives the formulas for $\lambda_3$ and $\lambda_5$. The formulas for $\lambda_2$ and $\lambda_4$ are clear.

    Let $d(n)$ be as defined in \autoref{lem:d_periodic}. From \eqref{eqn:identity_comp_2}, we have $d(n) = 4q(D_1, D_2) + 3 \overline{N}^2$, so we have the following values for $q(D_1, D_2)$ and $\overline{N}^2$:
    \begin{center}
    \begin{tabular}{|C|C|C|C|C|C|C|}
        \hline
        n \pmod{6} & 0 & 1 & 2 & 3 & 4 & 5 \\
        \hline
        d(n) & 0 & 7 & 4 & 3 & 4 & 7 \\
        \hline
        q(D_1, D_2) & 0 & 1 & 1 & 0 & 1 & 1 \\
        \hline
        \overline{N}^2 & 0 & 1 & 0 & 1 & 0 & 1 \\
        \hline
    \end{tabular}
    \end{center}
    Parts (i), (iv), (v) are now immediate. If $n \not\equiv 0 \pmod{3}$, then we have $q(D_1, D_2) = 1$, so $(D_1, D_2) \in \{\pm (1, 0), \pm (0, 1), \pm (1,1) \}$.\footnote{These correspond to the six units in the ring of Eisenstein integers.} The condition $n + D_1 + D_2 \equiv 0 \pmod{3}$ then implies (ii) and (iii).
\end{proof}

Write $n = 6t + u$ where $t \ge 0$ and $0 \le u \le 5$.
\begin{lemma}\label{lem:param_v2}
    Let $\Lambda \vdash [n]$ be an extremal set partition. Let $\lambda = (\lambda_1, \lambda_2, \lambda_3, \lambda_4, \lambda_5) \vDash n$ be the weak composition of \autoref{lem:weak_comp_of_extremal}. Then
    \begin{equation*}
        \lambda = (\lambda_1, t+\lambda_1, 2t, 2t-\lambda_1, t-\lambda_1) + \Delta(u, D_1, D_2, \overline{N}),
    \end{equation*}
    where
    \begin{multline*}
        \Delta(u, D_1, D_2, \overline{N}) \\
        = \left(0, \frac{u - 2D_1 + 4D_2 - 3\overline{N}}{6}, \frac{u + D_1 + D_2}{3}, \frac{u + D_1 - 2D_2}{3}, \frac{u-2D_1-2D_2+3\overline{N}}{6} \right),
    \end{multline*}
    with $D_1, D_2, \overline{N}$ as defined in \autoref{lem:identity_comp}.
\end{lemma}
\begin{proof}
    This is a straightforward calculation using \autoref{lem:param_v1}.
\end{proof}

We give the possible triples $(D_1, D_2, \overline{N})$ for each $0 \le u \le 5$ in \autoref{tab:Delta}, along with the corresponding $\Delta(u, D_1, D_2, \overline{N})$. The range for $a = \lambda_1$ in the table is computed using conditions \ref{item:P1} and \ref{item:P2}.

\begin{table}[ht]
    \centering
    \begin{tabular}{|c|c|c|c|c|c|c|}
        \hline
        $u$ & $D_1$ & $D_2$ & $\overline{N}$ & $\Delta(u, D_1, D_2, \overline{N})$ & range of $a$ & count \\
        \hline
        $0$ & $ 0$ & $ 0$ & $ 0$ & $(0, 0, 0, 0, 0)$  & $1 \le a \le t$ & $t$ \\
        \hline
        \multirow{6}{*}{$1$}
            & $-1$ & $ 0$ & $-1$ & $(0, 1, 0, 0, 0)$  & $1 \le a \le t - 1$ & \multirow{6}{*}{$6t + 1$} \\
        \cline{2-6}
            & $-1$ & $ 0$ & $ 1$ & $(0, 0, 0, 0, 1)$  & $1 \le a \le t$ & \\
        \cline{2-6}
            & $ 0$ & $-1$ & $-1$ & $(0, 0, 0, 1, 0)$  & $1 \le a \le t$ & \\
        \cline{2-6}
            & $ 0$ & $-1$ & $ 1$ & $(0, -1, 0, 1, 1)$ & $1 \le a \le t + 1$ & \\
        \cline{2-6}
            & $ 1$ & $ 1$ & $-1$ & $(0, 1, 1, 0, -1)$ & $0 \le a \le t - 1$ & \\
        \cline{2-6}
            & $ 1$ & $ 1$ & $ 1$ & $(0, 0, 1, 0, 0)$  & $0 \le a \le t$ & \\
        \hline
        \multirow{3}{*}{$2$}
            & $ 1$ & $ 0$ & $ 0$ & $(0, 0, 1, 1, 0)$  & $1 \le a \le t$ & \multirow{3}{*}{$3t + 1$} \\
        \cline{2-6}
            & $ 0$ & $ 1$ & $ 0$ & $(0, 1, 1, 0, 0)$  & $0 \le a \le t$ & \\
        \cline{2-6}
            & $-1$ & $-1$ & $ 0$ & $(0, 0, 0, 1, 1)$  & $1 \le a \le t$ & \\
        \hline
        \multirow{2}{*}{$3$}
            & $ 0$ & $ 0$ & $-1$ & $(0, 1, 1, 1, 0)$  & $1 \le a \le t$ & \multirow{2}{*}{$2t + 1$} \\
        \cline{2-6}
            & $ 0$ & $ 0$ & $ 1$ & $(0, 0, 1, 1, 1)$  & $1 \le a \le t + 1$ & \\
        \hline
        \multirow{3}{*}{$4$}
            & $-1$ & $ 0$ & $ 0$ & $(0, 1, 1, 1, 1)$  & $1 \le a \le t$ & \multirow{3}{*}{$3t + 2$} \\
        \cline{2-6}
            & $ 0$ & $-1$ & $ 0$ & $(0, 0, 1, 2, 1)$  & $1 \le a \le t + 1$ & \\
        \cline{2-6}
            & $ 1$ & $ 1$ & $ 0$ & $(0, 1, 2, 1, 0)$  & $0 \le a \le t$ & \\
        \hline
        \multirow{6}{*}{$5$}
            & $ 1$ & $ 0$ & $-1$ & $(0, 1, 2, 2, 0)$  & $1 \le a \le t$ & \multirow{6}{*}{$6t + 5$} \\
        \cline{2-6}
            & $ 1$ & $ 0$ & $ 1$ & $(0, 0, 2, 2, 1)$  & $1 \le a \le t + 1$ & \\
        \cline{2-6}
            & $ 0$ & $ 1$ & $-1$ & $(0, 2, 2, 1, 0)$  & $0 \le a \le t$ & \\
        \cline{2-6}
            & $ 0$ & $ 1$ & $ 1$ & $(0, 1, 2, 1, 1)$  & $0 \le a \le t + 1$ & \\
        \cline{2-6}
            & $-1$ & $-1$ & $-1$ & $(0, 1, 1, 2, 1)$  & $1 \le a \le t$ & \\
        \cline{2-6}
            & $-1$ & $-1$ & $ 1$ & $(0, 0, 1, 2, 2)$  & $1 \le a \le t + 1$ & \\
        \hline
    \end{tabular}
    \caption{Weak compositions $\lambda = (a, a+t, 2t, 2t-a, t-a) + \Delta(u, D_1, D_2, \overline{N})$ corresponding to extremal set partitions of $[n]$. Here, $n = 6t + u \ge 8$ where $0 \le u \le 5$.}
    \label{tab:Delta}
\end{table}

Conversely, we show:
\begin{lemma}\label{lem:i_to_v_implies_extremal}
    Let $\lambda = (\lambda_1, \lambda_2, \lambda_3, \lambda_4, \lambda_5) \vDash n$ be a weak composition satisfying \ref{item:P1} and \ref{item:P2}. Then there is a unique set partition $\Lambda \vdash [n]$ such that \eqref{eqn:arc_comp} holds. Moreover if (i)--(v) of \autoref{lem:param_v1} are satisfied, then $\Lambda$ is extremal.
\end{lemma}
\begin{proof}
    Existence, uniqueness, and $3$-noncrossingness of $\Lambda$ can be shown as in the proof of \autoref{lem:Lambda_lambda_prop_def}.

    Now assume that (i)--(v) of \autoref{lem:param_v1} are satisfied. We first show that $\nu_k \ge 0$ for $2 \le k \le 4$, where $\nu_k$ is as defined in \eqref{eqn:nu_k_def}. From the proof of \autoref{lem:param_v1}, we have that $\nu_2 = \lambda_1 \ge 0$ and $\nu_4 = \lambda_5 \ge 0$. Moreover,
    \begin{equation*}
        \nu_3 = \lambda_2 - \lambda_3 + \lambda_4 = \frac{1}{6} n - \frac{1}{3}(D_1 + D_2) - \frac{1}{2} \overline{N} \ge \frac{8}{6} - \frac{2}{3} - \frac{1}{2} \ge \frac{1}{6}.
    \end{equation*}
    Thus, \autoref{lem:arc_m_of_lambda} and \autoref{lem:identity_comp} apply, and we get
    \begin{equation*}
        n(n+6) - 12 \left(\abs{\Arc(\Lambda)} + m_\mathrm{odd}(\Lambda)\right) = 4q(D_1, D_2) + 3 \overline{N}^2 + 12 (\mu_1 \mu_4 - \nu_2 \nu_4).
    \end{equation*}
    From the proof of \autoref{lem:param_v1}, we also have $\mu_1 = \nu_2$ and $\mu_4 = \nu_4$, so $\mu_1 \mu_4 - \nu_2 \nu_4 = 0$. Then
    \begin{equation*}
        0 \le n(n+6) - 12 \left(\abs{\Arc(\Lambda)} + m_\mathrm{odd}(\Lambda)\right) \le 7,
    \end{equation*}
    so $\Lambda$ is extremal.
\end{proof}

We will also denote the set partition of \autoref{lem:i_to_v_implies_extremal} by $\Lambda_\lambda$. This agrees with the notation in \autoref{lem:Lambda_lambda_prop_def} whenever they are both defined.

\begin{proof}[Proof of \autoref{thm:K_closed_form}]
    For $n \le 7$, we can compute the extremal set partitions explicitly. These are tabulated in \autoref{tab:extremal_le_7}.

    \begin{table}[ht]
        \centering
        \begin{tabular}{|c|>{\raggedright\arraybackslash}m{0.55\textwidth}|c|}
            \hline
            $n$ & extremal $\Lambda \vdash [n]$ & count \\
            \hline
            $1$ & $1$ & $1$ \\
            \hline
            $2$ & $12$ & $1$ \\
            \hline
            $3$ & $123$ & $1$ \\
            \hline
            $4$ & $1234$, $13 \mid 24$ & $2$ \\
            \hline
            $5$ & $12345$, $124 \mid 35$, $13 \mid 245$, $134 \mid 25$, $14 \mid 235$ & $5$ \\
            \hline
            $6$ & $1346 \mid 25$ & $1$ \\
            \hline
            $7$ & $12457 \mid 36$, $13457 \mid 26$, $13467 \mid 25$, $1347 \mid 256$, $135 \mid 26 \mid 47$, $14 \mid 26 \mid 357$, $1457 \mid 236$, $15 \mid 246 \mid 37$ & $8$ \\
            \hline
        \end{tabular}
        \caption{The extremal set partitions $\Lambda \vdash [n]$ for $n \le 7$. Here, the vertical bar separates parts of $\Lambda$, which are written as strings of their elements. For example, $13 \mid 24$ denotes $\{\{1,3\}, \{2,4\}\}$.}
        \label{tab:extremal_le_7}
    \end{table}

    Now suppose $n \ge 8$. It suffices to determine which weak compositions can arise from extremal set partitions in \autoref{lem:weak_comp_of_extremal}. These must have the form given by \autoref{lem:param_v2}, satisfying \ref{item:P1} and \ref{item:P2}, with $D_1, D_2, \overline{N}$ satisfying (i)--(v) of \autoref{lem:param_v1}. The possibilities are given in \autoref{tab:Delta}. Conversely, \autoref{lem:i_to_v_implies_extremal} implies that each entry of \autoref{tab:Delta} yields a valid extremal set partition.
\end{proof}

\section{The length statistic}

We continue to assume $n \ge 8$. \autoref{prop:extremal_properties} (iv) states that for an extremal set partition $\Lambda \vdash [n]$, we have $\ell(\Lambda) \in \{\lfloor n/3 \rfloor, \lceil n/3 \rceil\}$. We now use results from the previous section to count extremal set partitions having each of these lengths.

\begin{lemma}
    Let $\lambda = (\lambda_1, \lambda_2, \lambda_3, \lambda_4, \lambda_5) \vDash n$ be a weak composition satisfying \ref{item:P1} and \ref{item:P2}. Then $\ell(\Lambda_\lambda) = \lambda_3$.
\end{lemma}
\begin{proof}
    Let $\Lambda = \Lambda_\lambda$. By \autoref{lem:arc_m_of_lambda}, we have $\abs{\Arc(\Lambda)} = \lambda_1 + \lambda_2 + \lambda_4 + \lambda_5$. Thus, $\ell(\Lambda) = n - \abs{\Arc(\Lambda)} = \lambda_3$.
\end{proof}

\begin{lemma}
    Let $\lambda = (\lambda_1, \lambda_2, \lambda_3, \lambda_4, \lambda_5) \vDash n$ be a weak composition satisfying \ref{item:P1}, \ref{item:P2}, and (i)--(v) of \autoref{lem:param_v1}, where $D_1, D_2$ are as defined in \autoref{lem:identity_comp} with respect to $\lambda$. Then
    \begin{equation*}
        \lambda_3 = \begin{cases}
            \lfloor n/3 \rfloor + 1 & \text{if } D_1 + D_2 \ge 1, \\
            \left\lfloor n/3 \right\rfloor & \text{otherwise}.
        \end{cases}
    \end{equation*}
\end{lemma}
\begin{proof}
    This is immediate by \autoref{lem:param_v1}.
\end{proof}

From the previous lemmas and \autoref{tab:Delta}, we can compute the counts of extremal set partitions of each possible length. We record these counts in \autoref{tab:length}. Note that in any case, there are extremal set partitions of lengths $\lfloor n/3 \rfloor$ and $\lceil n/3 \rceil$.

\begin{table}[ht]
    \centering
    \begin{tabular}{|c|c|c|}
        \hline
        \multirow{2}{*}{$u$} & \multicolumn{2}{c|}{$\ell(\Lambda)$} \\
        \cline{2-3}
            & $\lfloor n/3 \rfloor$ & $\lfloor n/3 \rfloor + 1$ \\
        \hline
        $0$ & $t$      & $0$      \\
        \hline
        $1$ & $4t$     & $2t + 1$ \\
        \hline
        $2$ & $t$      & $2t + 1$ \\
        \hline
        $3$ & $2t + 1$ & $0$      \\
        \hline
        $4$ & $2t + 1$ & $t + 1$  \\
        \hline
        $5$ & $2t + 1$ & $4t + 4$ \\
        \hline
    \end{tabular}
    \caption{The number of extremal set partitions of $[n]$ of each possible length for $n \ge 8$. Here, $n = 6t + u$ with $0 \le u \le 5$ as in the previous section.}
    \label{tab:length}
\end{table}

\begin{remark}\label{rmk:improved_bound}
    The above results recover and can be used to strengthen \eqref{eqn:vera_lower_bound} and \eqref{eqn:rough_lower_bound}. We leave the details to the interested reader.
\end{remark}

\section*{Formal verification}

The main results \autoref{thm:max_arc_plus_m} and \autoref{thm:K_closed_form} have both been autoformalized in Lean 4 using Claude. The formal statements and proofs are available at:
\begin{center}
    \url{https://github.com/mlyean/lean-nc-max}.
\end{center}

\section*{AI usage statement}

We used Claude Opus 5.5 in conducting this work. The main theorems were conjectured by the author without AI-assistance. The identity in \autoref{lem:identity} was discovered using Claude. The strategy for the proof of \autoref{thm:K_closed_form} taken here combines ideas of the author with some details filled in using Claude. The main text is written by the author, with the exception that Claude was used to help prepare some of the tables. The author takes full responsibility for the correctness of its results.

\printbibliography

@unpublished{lim2026asymptotics,
  title={On asymptotics of unitriangular groups},
  author={Lim, Ming Yean},
  note={In preparation},
  url={https://www.mat.univie.ac.at/~slc/wpapers/FPSAC2026/3.pdf},
  year={2026}
}

@article{andre1995basic,
  title={Basic characters of the unitriangular group},
  author={Andr{\'e}, Carlos A M},
  journal={Journal of Algebra},
  volume={175},
  number={1},
  pages={287--319},
  year={1995},
  publisher={Academic Press},
  doi={10.1006/jabr.1995.1187}
}

@article{andre2004hecke,
  title={Hecke algebras for the basic characters of the unitriangular group},
  author={Andr{\'e}, Carlos A M},
  journal={Proceedings of the American Mathematical Society},
  volume={132},
  number={4},
  pages={987--996},
  year={2004},
  doi={10.1090/S0002-9939-03-07143-0}
}

@article{marberg2011combinatorial,
  title={Combinatorial methods of character enumeration for the unitriangular group},
  author={Marberg, Eric},
  journal={Journal of Algebra},
  volume={345},
  number={1},
  pages={295--323},
  year={2011},
  publisher={Elsevier},
  doi={10.1016/j.jalgebra.2011.07.035}
}

@article{mantel1907problem,
  author  = {Mantel, W.},
  title   = {Problem 28 ({S}olution by {H}. {G}ouwentak, {W}. {M}antel, {J}. {T}eixeira de {M}attes, {F}. {S}chuh and {W}. {A}. {W}ythoff)},
  journal = {Wiskundige Opgaven},
  volume  = {10},
  year    = {1907},
  pages   = {60--61},
}

@book{zhao2023graph,
  title={Graph Theory and Additive Combinatorics: Exploring Structure and Randomness},
  author={Zhao, Yufei},
  year={2023},
  publisher={Cambridge University Press},
  doi={10.1017/9781009310956}
}

@article{chen2007crossings,
  author = {Chen, William Y. C. and Deng, Eva Y. P. and Du, Rosena R. X. and Stanley, Richard P. and Yan, Catherine H.},
  title = {Crossings and nestings of matchings and partitions},
  journal = {Transactions of the American Mathematical Society},
  volume = {359},
  number = {4},
  year = {2007},
  pages = {1555--1575},
  doi = {10.1090/S0002-9947-06-04210-3}
}

@misc{pak2015higman,
  title={On Higman's $k(U_n(\mathbb{F}_q))$ conjecture},
  author={Pak, Igor and Soffer, Andrew},
  eprinttype={arXiv},
  eprint={1507.00411},
  primaryClass={math.CO},
  year={2015}
}

@article{vera2003conjugacy,
  title={Conjugacy classes in unitriangular matrices},
  author={Vera-L{\'o}pez, Antonio and Arregi, J. M.},
  journal={Linear Algebra and its Applications},
  volume={370},
  pages={85--124},
  year={2003},
  publisher={Elsevier},
  doi={10.1016/S0024-3795(03)00371-9}
}

@article{higman1960enumerating,
  title={Enumerating $p$-groups. I: Inequalities},
  author={Higman, Graham},
  journal={Proceedings of the London Mathematical Society},
  series={3},
  volume={10},
  number={1},
  pages={24--30},
  year={1960},
  publisher={Oxford University Press},
  doi={10.1112/plms/s3-10.1.24}
}

\end{document}